\documentclass[hidelinks,11pt]{amsart}
\usepackage{amsmath,amsthm,amsfonts,amssymb}
\usepackage{parskip,fullpage}
\usepackage{hyperref}
\usepackage[dvipsnames]{xcolor}
\usepackage{comment}
\usepackage{graphicx}
\usepackage{geometry}
\usepackage[shortlabels]{enumitem}
\usepackage[table]{colortbl}
\usepackage{pgfplots}
\pgfplotsset{compat=1.18}
\usepackage{subcaption}
\hypersetup{
    colorlinks=true,
    citecolor=red,
    urlcolor=blue
}

\usepackage[
backend=biber,
style=alphabetic,
sorting=nyt,
maxnames=99,
giveninits=true,
]{biblatex}
\numberwithin{equation}{section}
\newtheorem{theorem}{Theorem}[section]
\newtheorem{lemma}[theorem]{Lemma}
\newtheorem{remark}[theorem]{Remark}

\newtheorem{corollary}[theorem]{Corollary}
\newtheorem{proposition}[theorem]{Proposition}
\newtheorem{definition}[theorem]{Definition}
\newtheorem{example}[theorem]{Example}
\newtheorem{conjecture}[theorem]{Conjecture}

\newtheorem{problem}[theorem]{Problem}

\newtheorem{manualtheoreminner}{Theorem}
\newenvironment{manualtheorem}[1]{%
  \IfBlankTF{#1}
    {\renewcommand{\themanualtheoreminner}{\unskip}}
    {\renewcommand\themanualtheoreminner{#1}}%
  \manualtheoreminner
}{\endmanualtheoreminner}

\newtheorem{manualpropositioninner}{Proposition}
\newenvironment{manualproposition}[1]{%
  \IfBlankTF{#1}
    {\renewcommand{\themanualpropositioninner}{\unskip}}
    {\renewcommand\themanualpropositioninner{#1}}%
  \manualpropositioninner
}{\endmanualpropositioninner}

\newtheorem{manualprobleminner}{Problem}
\newenvironment{manualproblem}[1]{%
  \IfBlankTF{#1}
    {\renewcommand{\themanualprobleminner}{\unskip}}
    {\renewcommand\themanualprobleminner{#1}}%
  \manualprobleminner
}{\endmanualprobleminner}

\def\NN{\mathbb{N}}

\def\QQ{\mathbb{Q}}
\def\RR{\mathbb{R}}
\def\CC{\mathbb{C}}

\def\a{\alpha}

\def\diag{\operatorname{diag}}
\def\Gr{\operatorname{Gr}}
\def\S{\mathcal{S}}
\def\Sym{\operatorname{Sym}}

\def\tr{\operatorname{tr}}
\def\bd{\operatorname{bd}}

\def\In{\operatorname{In}}

\newcommand{\suchthat}{\;\ifnum\currentgrouptype=16 \middle\fi|\;}

\title{Eigenvalues of locally positive semidefinite matrices: Frames, Grassmannians, Graphs, and the GTZ Conjecture}
\author{Jose Acevedo}
\address{Independent Researcher, Bucaramanga, Colombia}
\email{jacevedo.math@gmail.com}

\author{Grigoriy Blekherman}
\address{School of Mathematics, Georgia Institute of Technology, 686 Cherry Street Atlanta, GA 30332, USA}
\email{greg@math.gatech.edu}

\author{Sebastian Debus}
\address{Fachbereich Mathematik und Statistik, Universität Konstanz, 78457 Konstanz, Germany}
\email{sebastian.debus@uni-konstanz.de}

\author{Seokbin Lee}
\address{School of Mathematics, Georgia Institute of Technology, 686 Cherry Street Atlanta, GA 30332, USA}
\email{slee3379@gatech.edu}

\author{Cordian Riener}
\address{Department of Mathematics and Statistics, UiT - the Arctic University of Norway, 9037 Troms\o, Norway}
\email{cordian.riener@uit.no}
\date{\today}
\subjclass[2020]{Primary 15A18; Secondary 15A29, 15B48, 42C15, 90C23, 05C50}
\keywords{Locally positive semidefinite matrices, inverse eigenvalue problem, real equiangular tight frames, Grassmannians, Plücker coordinates, polynomial optimization, Goreinov-Tyrtyshnikov-Zamarashkin conjecture, graph inertia.}
\thanks{Grigoriy Blekherman was partially supported by the Simons Travel Award for Mathematicians SFI-MPS-TSM-00023534. Cordian Riener acknowledges support by the Trond Mohn foundation TMF2025UIT02}
\begin{document}

\begin{abstract}
We develop polynomial optimization formulations, in Pl\"{u}cker coordinates, of some problems related to locally positive semidefinite (psd) matrices and the conjecture by Goreinov, Tyrtyshnikov, and Zamarashkin (GTZ) in matrix approximation \cite{goreinov1997theory}. Our formulations are suitable for certified computational methods. We partially 
resolve two conjectures posed in \cite{acevedo2026nonconvexity} and settle the GTZ conjecture for all $n\leq 7$. We describe interesting connections between spectra of locally psd matrices and real equiangular tight frames and inertia of graphs in spectral graph theory. We also disprove a conjecture of \cite{blekherman2022hyperbolic} on realizability of spectra of locally psd matrices via diagonal rescalings.
\end{abstract}
\maketitle

\section{Introduction}

We explore connections between eigenvalues of locally positive semidefinite (psd) matrices and other areas of mathematics. A symmetric matrix is \emph{$d$-locally psd} if every $d\times d$ principal submatrix is psd. Originally, locally psd matrices were introduced in connection with semidefinite optimization \cite{blekherman2022sparse}. They also see applications in quantum coherence \cite{johnston2022absolutely}. The dual cone is the cone of matrices of bounded factor width, which are also important in optimization \cite{boman2005factor}.

The geometry of the eigenvalue region of locally psd matrices (as a subset of $\RR^n$) was explored in \cites{blekherman2022hyperbolic, kozhasov2023eigenvalues, acevedo2026nonconvexity}. The question of convexity of the eigenvalue region was raised in \cite{blekherman2022hyperbolic}, where convexity was shown for $d \in \{1, n - 1\}$. In \cite{kozhasov2023eigenvalues} it was shown that this region is not convex for $n=4$ and $d=2$. We showed in \cite{acevedo2026nonconvexity} that this region is not convex for all $2\leq d\leq n-2$. We now explore how the eigenvalue region is related to several problems in other areas of mathematics spanning frame theory, matrix analysis, graph theory, and Grassmannian packing problems.

As an appetizer, we establish a connection with real equiangular tight frames (ETFs), a well-studied subject \cites{Sustik07, fickus2016tablesexistenceequiangulartight, Waldron18}. We show that the existence of a $2$-locally psd matrix with a certain collection of eigenvalues is equivalent to the existence of a real equiangular tight frame in certain dimensions. It was shown in \cite{blekherman2022hyperbolic} that the set of possible eigenvalues of $d$-locally psd matrices sits inside the hyperbolicity cone $H(e_d)$ of the $d$-th elementary symmetric polynomial $e_d$. This containment is usually strict. The points corresponding to real ETFs lie on the boundary of the hyperbolicity cone of $e_2$, and have only two distinct coordinates.

We continue analyzing $d$-locally psd matrices with only two distinct eigenvalues. We show that understanding such matrices leads to natural optimization problems over the Grassmannian. These can be formulated in two ways: as polynomial optimization problems over Pl\"ucker coordinates, and as geometric minimax problems. In short, we want to find a $k$-dimensional subspace of $\RR^n$ whose smallest first principal angle with a $d$-dimensional coordinate subspace is as large as possible. This parallels similar Grassmannian packing problems \cites{conway1996packing, BargNogin2002, dhillon2008packings}. A closely related optimization problem was investigated by Nesterenko \cite{Nesterenko} in light of a conjecture by Goreinov, Tyrtyshnikov, and Zamarashkin (GTZ) \cite{goreinov1997theory} originating from studying low-rank matrix approximations.

Unlike other approaches, the polynomial optimization formulation turns out to be suitable to computational approaches. Using it, we solve some open cases of these problems, including the partial resolutions of conjectures posed in \cite{acevedo2026nonconvexity} and the first two open cases of the GTZ conjecture: ($n=6$, $k=3$) and $(n=7,k=3)$, with $(n=7,k=4)$ following by duality. Our results are summarized in Tables \ref{table: optimal values} and \ref{table: nesterenko}. This settles the GTZ conjecture for all $n\leq 7$.
Some of the reduction steps allowing for a large certified computation may be interesting in themselves and are described in Section \ref{subsection: nesterenko}. This may lead to certified proofs of more instances of the GTZ conjecture in the future.

Next, we establish a tight connection of $2$-locally psd matrices to spectral graph theory and specifically to bounds on orders of graphs with few negative eigenvalues \cites{akbari2004signatures, charles2013npo}. This allows us to prove interesting consequences for inertia of $2$-locally psd matrices, and relates the study of $2$-locally psd matrices to the problem of classifying graphs in terms of their inertia, which was initially investigated by Torga\v{s}ev \cites{torgasev1985negative, torgasev1985graphs, torgasev1989maximal, torgasev1992numbers}.

Finally, we continue a line of investigation started in \cite{blekherman2022hyperbolic} about eigenvalues of locally psd matrices which lie on the boundary of the hyperbolicity cone of $e_d$. A $d$-locally psd matrix is called locally singular if all of its $d\times d$ principal minors are zero; this is equivalent to the spectrum of this matrix lying on the boundary of the hyperbolicity cone. It was shown in \cite[Theorem~2.8]{blekherman2022hyperbolic} that all invertible $(n,d)$-locally singular matrices with $2< d<n-1$ or $(n,d)=(4,2)$ are diagonal rescalings of the special matrix $G(n,d)$ with $1$'s on the diagonal and $-\frac{1}{d-1}$ as off-diagonal entries, i.e., they have the form $DG(n,d)D$ where $D$ is an invertible diagonal matrix. It was conjectured that all possible eigenvalues with exactly one negative entry which lie on the boundary of the hyperbolicity cone of $e_d$ actually come from diagonal rescalings of $G(n,d)$; this was shown to hold for $n=4$ and $d=2$. We characterize eigenvalues of diagonal rescalings of $G(n,d)$ via testing whether a certain rational function, whose coefficients are entirely determined by the eigenvalues, intersects a horizontal line at $n$ points. From this characterization it follows that in all other cases with $2\leq d\leq n-2$ this conjecture is false. 

\subsection{Summary of the main results} First, we establish a connection between spectra of locally psd matrices and the existence of real equiangular tight frames. We consider the open problem of classifying pairs $(n, k)$ such that there is a real equiangular tight frame of $n$ vectors in $\RR^k$. For this problem, there are some partial results \cite{Sustik07} and an equivalent characterization in terms of a certain class of strongly regular graphs \cites{Waldron09, fickus2015detailing}, but a complete classification is unknown.

The boundary of the set of vectors of eigenvalues of $d$-locally psd matrices currently lacks a simple characterization, and here we provide a reason why this problem is difficult. The minimal $t$ such that 
\[(\underbrace{1,\dots,1}_{n-k},\underbrace{t,\dots,t}_k)\] lies in the hyperbolicity cone of $e_2$ can be computed as a root of the univariate polynomial $e_2(1,\dots,1,t,\dots,t)$. On the other hand, understanding the minimal $t$ such that the point is a vector of eigenvalues of a $2$-locally psd matrix is rather complicated. In fact, the existence of a real ETF of $n$ vectors in $\RR^k$ is equivalent to the point on the boundary of the hyperbolicity cone of $e_2$ being realized as a vector of eigenvalues of a $2$-locally psd matrix. This is made precise in the following theorem.

\begin{manualtheorem}{\ref{thm: real etf and 2-locally psd}}
    Let $2 \leq k \leq n$. If we define the real number
    \[
    \omega(n,k) = \frac{(k-n)k + \sqrt{(n-k)k(n-1)}}{k(k-1)}
    \]
    and define the $n$-tuple
    \[
    \Omega(n, k) = (\underbrace{1, \ldots, 1}_{n-k}, \underbrace{\omega(n, k), \ldots, \omega(n, k)}_{k}),
    \]
    then the following are equivalent:
    \begin{enumerate}
        \item[(i)] There exists a real equiangular tight frame of $n$ vectors in $\RR^k$;
        \item[(ii)] $\Omega(n, k) \in \lambda(\S^{n, 2})$.
    \end{enumerate}
\end{manualtheorem}

We prove this by an explicit construction: if $S = \begin{bmatrix}
s_1 &\cdots &s_n     
\end{bmatrix} \in \RR^{k \times n}$ is a real equiangular tight frame and $P=S^\top (SS^\top)^{-1}S$ is the orthogonal projection matrix onto its row space, then $I_n+(\omega(n,k)-1)P$ is $2$-locally psd with symmetric spectrum $\Omega(n,k)$. Conversely, for $k\leq n-2$ every $2$-locally psd matrix with symmetric spectrum $\Omega(n,k)$ arises in this way. 

As seen above, real ETFs correspond to special 2-locally psd matrices with only two distinct eigenvalues. This naturally leads to the following generalization.
\begin{manualproblem}{\ref{prob: minimal t}}
For $2 \leq d \leq n - 2$ and $2 \leq k \leq n - 2$, find \[
t_{n,d,k} := \min\left\{ t \in \RR \mid v_k(n,t) = (\underbrace{1,\ldots,1}_{n-k},\underbrace{t,\ldots,t}_{k})\in \lambda(\S^{n,d})\right\}. 
\]
\end{manualproblem}
Finding $t_{n,d,k}$ can be naturally reformulated as a problem on the Grassmannian $\operatorname{Gr}(k,n)$:
\begin{manualproblem}{\ref{prob: best subspace}}
Determine a $k$-dimensional subspace $V$ of $\mathbb{R}^n$ such that the smallest principal angle between $V$ and any $d$-dimensional coordinate subspace of $\RR^n$ is as large as possible. 
\end{manualproblem}
We show that Problem \ref{prob: minimal t} can be stated as a polynomial optimization problem in the Pl\"{u}cker coordinates of $\operatorname{Gr}(k,n)$ as in Problem \ref{prob: real grassmannian}. Using this formulation, we solve the problem in the cases 
\[
(n, d, k) \in \{(5, 2, 2), (6, 2, 2), (6, 3, 2), (6, 3, 3)\},
\]
which resolves \cite[Conjecture~5.3]{acevedo2026nonconvexity} and, for $n = 6$,  \cite[Conjecture~5.4]{acevedo2026nonconvexity}. Table \ref{table: optimal values} summarizes the known optimal values for $t_{n, d, k}$, including these cases.

We also relate these equivalent formulations to a long-standing conjecture by Goreinov, Tyrtyshnikov, and Zamarashkin \cite{goreinov1997theory} and its reformulations due to Nesterenko \cite{Nesterenko}. The conjecture has been resolved for the special case $(n, k) = (4, 2)$ \cite{Nesterenko} and the more general case $k = 2$ \cites{sengupta2026submatrices, nesterenko2026submatrices}, leaving the cases $3 \leq k \leq n - 3$ open. We prove this conjecture for 
\[
(n, k) \in \{ (6, 3), (7, 3), (7, 4)\}
\]
by a similar computational approach using inequalities on Pl\"ucker coordinates. Table \ref{table: nesterenko} summarizes previous results and our contributions.

Moreover, we describe another connection of spectra of locally psd matrices to spectral graph theory. We relate the inertia of locally singular matrices in $\S^{n, 2}$ to the inertia of nonsingular graphs. 

\begin{manualproposition}{\ref{prop:nonsingular graphs}}
There is a bijection $\mathcal{F}$  between diagonal congruence classes of invertible, locally singular matrices in $\S^{n, 2}$ and nonsingular graphs on $n - 1$ vertices, such that $\mathcal{F}$ relates the inertias of the two objects in the following way: if $[B]$ is a diagonal congruence class corresponding to a graph $\mathcal{F}([B]) = G$, then
\begin{align*} 
\#\lambda_{>0}(B) = 1 + \#\lambda_{<0}(G), \; \; \; \; \#\lambda_{<0}(B) = \#\lambda_{>0}(G).
\end{align*}
\end{manualproposition}

Graphs with fixed numbers of positive or negative eigenvalues have been the subject of extensive research \cites{torgasev1985negative, torgasev1989maximal, charles2013npo, duan2022positive}. A function $f: \NN \to \NN$ was introduced in \cite{akbari2004signatures} as a way to bound the rank of a graph as a function of the count of its negative eigenvalues. We prove that understanding the behavior of this function is equivalent to understanding which vectors on the boundary of $H(e_2^n)$ are viable symmetric spectra of matrices diagonally congruent to $G(n, 2)$.

\begin{manualtheorem} {\ref{thm:inertia rank equivalence}} For $t \geq 1$, we have
\[
f(t) + 1 = \max\left\{\operatorname{rank} B : B \in \S^{n, 2} \text{ is locally singular for some } n, \quad  \#\lambda_{>0}(B) \leq t + 1\right\}.
\]
\end{manualtheorem}

Along the way, we prove in Proposition \ref{prop:f and npo} that a separate function $NPO: \NN \to \NN$, introduced in \cite{charles2013npo} and defined in terms of nonpositive eigenvalues of a graph, is in fact equivalent to $f$ up to shifting of indices, connecting this work to \cite{akbari2004signatures}.

Finally, we extend the analysis initiated in \cite[Section~8]{blekherman2022hyperbolic} to understand the set of feasible symmetric spectra arising from a matrix diagonally congruent to $G(n, d)$: if $D$ is an invertible diagonal matrix, then what are the possible vectors of eigenvalues of $DG(n, d)D$? Since $G(n, d)$ has exactly one negative eigenvalue, it follows from Sylvester's law of inertia that $DG(n, d)D$ necessarily also has exactly one negative eigenvalue. It was conjectured in \cite[Conjecture~8.1]{blekherman2022hyperbolic} that this is also sufficient; if a vector in the boundary of $H(e_d)$ has exactly  one negative coordinate, then it is a symmetric spectrum of $DG(n, d)D$ for some $D$. This conjecture was shown for $(n, d) = (4, 2)$ in \cite[Theorem~8.2]{blekherman2022hyperbolic}.

We characterize eigenvalues of diagonal rescalings of $G(n,d)$ by testing whether a certain rational function, whose coefficients are entirely determined by the eigenvalues, intersects a horizontal line at $n$ points.

\begin{manualtheorem}{\ref{thm: horizontal line test}}
    Let $\omega \in (\RR \setminus \{0\})^n$ satisfy $e_d(\omega) = 0$. Let
\[
P_i = (-1)^{i}e_i (\omega), \quad i \in \{0, \ldots, n\}.
\]
The following are equivalent:
\begin{enumerate}
    \item[(i)] There is an invertible diagonal matrix $D$ such that the symmetric spectrum of $DG(n, d)D$ is $\omega$;
    \item[(ii)] There is a horizontal line intersecting the rational function
    \[
    F(t) = t^{d - n}\sum_{\substack{0 \leq i \leq n \\ i \neq d}} \frac{d}{d - i}P_it^{n-i}
    \]
    $n$ times on the interval $(0, \infty)$, counting multiplicity.
\end{enumerate}
\end{manualtheorem}

By invoking Theorem \ref{thm: horizontal line test}, we provide an alternative proof of \cite[Theorem~8.2]{blekherman2022hyperbolic} that offers more intuition as to why it is true for $(n, d) = (4, 2)$. Also, we disprove \cite[Conjecture~8.1]{blekherman2022hyperbolic} for all $n \geq 5$ and $2 \leq d \leq n - 2$ (Theorems \ref{thm:conjecture counterexample k>=3} and \ref{thm:conjecture counterexample k=2}), highlighting the special status of $(n, d) = (4, 2)$.

\subsection{Notation and Terminology}

We will adopt the notation and terminology of \cite{acevedo2026nonconvexity}. 
We will let $\S^{n, d}$ denote the set of \emph{$d$-locally positive semidefinite} ($d$-locally psd) matrices of size $n \times n$, i.e., $A \in \S^{n, d}$ when all principal $d \times d$ submatrices of $A$ are positive semidefinite. In addition, when all $d \times d$ principal minors of $A$ vanish, we will say that $A$ is \emph{$(n,d)$-locally singular}.

We will denote by $\lambda(\S^{n, d})$ the set of real-valued $n$-tuples $(\lambda_1, \ldots, \lambda_n)$ such that there is a matrix $A \in \S^{n, d}$ with spectrum $\{\lambda_1, \ldots, \lambda_n\}$. In this case, we will call $(\lambda_1, \ldots, \lambda_n)$ the \emph{symmetric spectrum} of $A$. All permutations of $(\lambda_1,\dots,\lambda_n)$ are also symmetric spectra of $A$.

We will define a particular matrix $G(n, d)$ in $\S^{n, d}$ as
\[
G(n, d) = \frac{d}{d-1}I_n-\frac{1}{d-1}\mathbf{1}\mathbf{1}^\top.
\]

We will denote by $\rho(A)$ the set of singular values of a matrix $A$.

We will say that two matrices $A$ and $B$ of size $n \times n$ are \emph{diagonally congruent} if there is an invertible diagonal $n \times n$ matrix $D$ such that $B = DAD$. We call the matrix $DAD$ a \emph{diagonal rescaling} of $A$.

For $n \in \NN$ and $d \in [n]$, we will define $e_d^n$ as the $d$-th elementary symmetric polynomial in $n$ variables, given by
\[ 
e_d^n(x_1,\ldots,x_n) = \sum_{1 \leq i_1 < \ldots < i_d \leq n} x_{i_1}\cdots x_{i_d},
\]
and for $d = 0$, we will define $e_0^n$ to be the constant 1 polynomial. When writing $e_d^n$, we will sometimes suppress the number of variables $n$ and simply write $e_d$ when the number of variables is clear from context.

The \emph{hyperbolicity cone} of $e_d$ with respect to the all-ones vector $\mathbf{1} \in \RR^n$ is
\[
H(e_d)=\{x\in\RR^n\,\suchthat\, e_1(x)\ge0,\dots,e_d(x)\ge0\}.
\]
We will write $\bd H(e_d)$ (resp. $\bd \lambda(\S^{n, d})$) to denote the topological boundary of $H(e_d)$ (resp. $\lambda(\S^{n, d})$) as a subset of $\RR^n$.

For a univariate polynomial $g(t)$, we will write $[t^i] g(t)$ for the coefficient of the monomial $t^i$ in $g(t)$.

We will denote by $\Gr(k, n)$ the Grassmannian of $k$-dimensional subspaces of $\RR^n$.

For positive integers $k \leq n$ and $M \in \RR^{k \times n}$ and $J \in \binom{[n]}{k}$ we will write $M_J$ for the $k \times k$ submatrix of $M$ with columns indexed by $J$. When $A \in \RR^{n \times n}$, we will write $A_J$ to denote the $k \times k$ principal submatrix of $A$ whose rows and columns are indexed by $J$.

For $n \geq k \geq 2$, we will denote the real numbers 
\[\omega(n,k) = \frac{(k-n)k + \sqrt{(n-k)k(n-1)}}{k(k-1)}, \quad {\omega^*(n,k)} = \frac{(k-n)k - \sqrt{(n-k)k(n-1)}}{k(k-1)}, 
\]
which are the roots of the quadratic polynomial 
\[
e_2(\underbrace{1,\ldots,1}_{n-k},\underbrace{t, \ldots,t}_{k}) \in \RR[t].
\]
We will write 
\begin{align} 
\label{eq: omega vk}
\Omega(n,k) = (\underbrace{1,\ldots,1}_{n-k},\underbrace{\omega(n,k),\ldots,\omega(n,k)}_{k}), \quad v_k(n,t)=(\underbrace{1,\ldots,1}_{n-k},\underbrace{t,\ldots,t}_{k})
\end{align}
so that in particular $\Omega(n, k) = v_k(n, \omega(n, k))$.

We will write the \emph{inertia} of a symmetric matrix $A$ as a triplet
\[
\In(A) = (\#\lambda_{>0}(A), \#\lambda_{<0}(A), \#\lambda_{=0}(A)),
\]
where each coordinate tracks the count of positive, negative, and zero eigenvalues of $A$ respectively.

\section{Real equiangular tight frames}

The main result of this section is Theorem \ref{thm: real etf and 2-locally psd} and its proof. Theorem \ref{thm: real etf and 2-locally psd} provides the equivalence of the existence of a real equiangular tight frame of $n$ vectors in $\RR^k$ to the containment of the point $v_k(n, \omega(n,k))$ in $\lambda(\S^{n,2})$, which gives a partial answer to Problem \ref{prob: minimal t} for $d = 2$.

For $2 \leq k \leq n$ a \textit{real frame} $\begin{bmatrix}
  s_1& s_2 & \cdots & s_n  
\end{bmatrix} \in \RR^{k\times n}$ is a finite collection of vectors $s_1, \ldots, s_n \in \RR^k$ of unit length. Every frame satisfies the inequality 
\begin{align} \label{eq:worst case coherence}
\max_{1 \leq i < j \leq n} |\langle s_i, s_j \rangle| \quad \geq \quad  \sqrt{\frac{n-k}{k(n-1)}}.  
\end{align}
The lower bound in \eqref{eq:worst case coherence} is known as the \textit{Welch bound}.
A frame in $\RR^k$ whose worst-case coherence attains the Welch bound is called a \emph{real equiangular tight frame}. We present an equivalent definition and refer to \cite{Sustik07,Waldron18} for background on real equiangular tight frames.
\begin{definition}\label{def:etf}
Let $2 \leq k \leq n$ be positive integers. A matrix $S = \begin{bmatrix}
    s_1 & s_2 & \cdots & s_n
\end{bmatrix}\in \mathbb{R}^{k \times n}$ is called a \emph{real equiangular tight frame} if 
\begin{enumerate}
    \item[(i)] $||s_i|| = 1$ for all $1 \leq i \leq n$;
    \item[(ii)] The columns are \emph{equiangular}, i.e., there is a constant $\alpha \geq 0$ such that $|\langle s_i, s_j \rangle | = \alpha$ for all $1 \leq i < j \leq n$; 
    \item[(iii)] The columns form a \emph{tight frame}, i.e., $SS^\top= \frac{n}{k}I_k$.
\end{enumerate}
\end{definition}

Examples include the Mercedes-Benz frame 
\[\frac{1}{2} \begin{bmatrix} 2 &  -1 & -1 \\ 0 & \sqrt{3} & -\sqrt{3} \end{bmatrix}\]
consisting of the third roots of unity in $\RR^2$, and the icosahedral frame
\begin{align} \label{eq: icosahedral etf}
\frac{1}{\sqrt{1 + \phi^2}}\begin{bmatrix}
0 & 0 & 1 & -1 & \phi & \phi \\
1 & -1 & \phi & \phi & 0 & 0 \\
\phi & \phi & 0 & 0 & 1 & -1
\end{bmatrix}, \quad \phi = \frac{1 + \sqrt5}2
\end{align}
consisting of six vectors in $\RR^3$ whose endpoints correspond to vertices of a regular icosahedron (one vertex from each antipodal pair).

Real equiangular tight frames do not exist for every pair of integers $n \geq k \geq 2$. Their existence is equivalent to the existence of certain strongly regular graphs \cite[Corollary~5.6]{Waldron09}, which are not fully classified either. Moreover, it can be shown that the constant $\alpha$ in Definition \ref{def:etf} (ii) is uniquely determined by the pair $(n,k)$ and equals the Welch bound from \eqref{eq:worst case coherence}. The cases $k \in \{n-1,n\}$ are known; in these cases, a real equiangular tight frame consists of the vertices of a regular simplex and of an orthonormal basis, respectively (see \cite[Section~2.2]{Sustik07}).

The relations between $\omega(n,k)$, the Welch bound, and $\lambda(\S^{n,2})$ are captured in Theorem \ref{thm: real etf and 2-locally psd}. 

\begin{proposition}\label{prop:lower bound}
    For $2 \leq k \leq n$, we have $\Omega(n,k) \in H(e_2) \cap \{e_2=0\}$. Moreover, if $t \in \RR$ satisfies $ v_k(n,t) \in \lambda(\S^{n,2})$, then $t \geq \omega(n,k)$.
\end{proposition}
\begin{proof}
We first verify the inclusion $\Omega(n,k) \in H(e_2) \cap \{e_2=0\}$. A calculation shows that 
\begin{align*}
&(k-1)e_1^n(\Omega(n,k)) \geq 0 \\
\iff &(n-k)(k-1)+(k-n)k+\sqrt{(n-k)k(n-1)} \geq 0 \\
\iff & \sqrt{(n-k)k(n-1)} \geq n-k \\
\iff & (n-k)n(k-1) \geq 0.
\end{align*}
Thus indeed $e_1^n(\Omega(n,k)) \geq 0$ holds.
We also have that
\[
e_2^n(v_k(n,t)) = \binom{n-k}{2}+k (n-k)t+ \binom{k}{2}t^2 = \binom{k}{2}(t-\omega(n,k))(t-{\omega^*(n,k)})\]
so indeed $e_2^n(\Omega(n, k)) =e_2( v_k(n, \omega(n, k))) = 0$.
Thus, $\Omega(n,k)$ lies on the boundary of $H(e_2)$.

The second part of the proposition follows from the inclusion $\lambda(\S^{n,2}) \subseteq H(e_2^n)$. 
\end{proof}

\begin{theorem}\label{thm: real etf and 2-locally psd}
    Let $2 \leq k \leq n$. If we define the real number
    \[
    \omega(n,k) = \frac{(k-n)k + \sqrt{(n-k)k(n-1)}}{k(k-1)}
    \]
    and define the $n$-tuple
    \[
    \Omega(n, k) = (\underbrace{1, \ldots, 1}_{n-k}, \underbrace{\omega(n, k), \ldots, \omega(n, k)}_{k}),
    \]
    then the following are equivalent:
    \begin{enumerate}
        \item[(i)] There exists a real equiangular tight frame of $n$ vectors in $\RR^k$;
        \item[(ii)] $\Omega(n, k) \in \lambda(\S^{n, 2})$.
    \end{enumerate}
\end{theorem}

\begin{proof}[Proof of Theorem \ref{thm: real etf and 2-locally psd}]
    First, for $k \in \{n - 1, n\}$, we observe that $\omega(n,k)=0$ and 
    \[\Omega(n, k) = (1,\ldots,1,0,\ldots,0) \in \lambda(\S^{n,2}). \] 
    Since a real equiangular tight frame always exists for these two families of pairs $(n,k)$, both (i) and (ii) always hold, so they are equivalent. So from now on, we assume $k \leq n - 2$.

    We first prove that (i) implies (ii). Assume that the matrix $S = \begin{bmatrix}
        s_1 & \cdots & s_n
    \end{bmatrix} \in \RR^{k \times n}$ is a real equiangular tight frame. Let $P=S^\top (SS^\top)^{-1}S$ denote the orthogonal projection matrix onto the row space of $S$ and define $M = I_n+(\omega(n,k)-1)P \in \Sym_n$. By construction, the matrix $M$ has symmetric spectrum $\Omega(n,k)$. 
    
    We claim that $M$ is $2$-locally psd. Observe that 
    \[P=S^\top \left( \frac{n}{k}I_k\right)^{-1}S = \frac{k}{n}\left( \langle s_i, s_j \rangle \right)_{1 \leq i,j \leq n}\]
with $\langle s_i,s_i \rangle = 1$ for $1 \leq i \leq n$ and 
\[
|\langle s_i, s_j \rangle| = \sqrt{\frac{n-k}{k(n-1)}}
\]
for all $1 \leq i < j \leq n$. Thus, the determinants and traces of all $2 \times 2$ principal submatrices of $M$ are equal. Every principal minor of size $2$ is equal to 
    \begin{align*}
      &\left( 1+(\omega(n,k)-1)\frac{k}{n}\right)^2-(\omega(n,k)-1)^2\frac{k^2}{n^2}\frac{n-k}{k(n-1)} \\
      & = \frac{\left( \sqrt{k(n-1)(n-k)}+k-n\right)^2}{(k-1)^2n^2}-\frac{(n-k)\left(k(1-n)+\sqrt{k(n-1)(n-k)}\right)^2}{(k-1)^2k(n-1)n^2} \\
      & = \frac{k(n-1)\left( \sqrt{k(n-1)(n-k)}+k-n\right)^2-(n-k)\left(k(1-n)+\sqrt{k(n-1)(n-k)}\right)^2}{(k-1)^2n^2k(n-1)}.
    \end{align*} 
    Let $\psi = k(n-1)(n-k)$. The numerator equals
    \begin{align*}
        & ~(kn-k-n+k)\psi + (2k(n-1)(k-n)+(n-k)2k(n-1))\sqrt{\psi}  \\ & +k(n-1)(k-n)^2 -(n-k)k^2(n-1)^2 \\
        & = n(k-1)\psi -k(k-1)(n-1)n(n-k) \\
        & = 0,
    \end{align*}
    so every $2 \times 2$ principal minor of $M$ is zero. 
     Moreover, every diagonal entry of $M$ is equal to 
     \[1+\frac{k}{n}(\omega(n,k)-1),\]
     which is nonnegative because
    \begin{align*}
         &1+\frac{k}{n}(\omega(n,k)-1) \geq 0 \\
         \iff &\frac{n}{k}+(\omega(n,k)-1) \geq 0 \\  
         \iff &\sqrt{(n-k)k(n-1)} \geq n-k \\ 
         \iff &(n-k)k(n-1)-(n-k)^2 \geq 0 \\
         \iff &(k-1)n(n-k) \geq 0.
    \end{align*}
    Thus, $M$ is indeed $2$-locally psd.

    To prove that (ii) implies (i), we assume that there exists a $2$-locally psd matrix $M$ with symmetric spectrum $\Omega(n,k)$. Let $P \in \Sym_n$ be the orthogonal projection matrix onto the $\omega(n,k)$-eigenspace of $M$, so that \[M=I_n+(\omega(n,k)-1)P, \quad P^2=P, \quad \operatorname{rank}(P)=k, \quad \tr (P)=k.\]
    Since $e_2(\Omega(n,k))=0$, we observe that every $2 \times 2$ principal minor of $M$ vanishes: $M_{ii}M_{jj}-M_{ij}^2 = 0$ for all $1 \leq i < j \leq n$. Observe that for all $i \neq j$, the following identities hold:
    \[ M_{ii} = 1 + (\omega(n,k)-1)P_{ii}, \quad M_{ij} = (\omega(n,k)-1)P_{ij}, \quad \sum_{i=1}^n P_{ii} = \tr (P) = k, \quad P_{ii}=\sum_{j=1}^n P_{ij}^2,\] where the last equality follows from $P^2=P$ and the fact that $P$ is symmetric.
    Writing $\omega = \omega(n, k)$, we have
    \begin{align*}
        & M_{ii}M_{jj}  = M_{ij}^2 \\
        \iff & (1 + (\omega-1)P_{ii})(1 + (\omega-1)P_{jj})  = (\omega-1)^2P_{ij}^2 \\
        \implies & \sum_{j \neq i} (1+(\omega-1)P_{ii})(1 + (\omega-1)P_{jj})  = (\omega-1)^2\sum_{j \neq i}P_{ij}^2 \\
        \iff & \sum_{j \neq i} \left(1 + (\omega-1)P_{ii}+(\omega-1)P_{jj}+(\omega-1)^2P_{ii}P_{jj} \right)  = (\omega-1)^2(P_{ii}-P_{ii}^2) \\ 
        \iff & (n-1)(1+(\omega-1)P_{ii})+(\omega-1)(k-P_{ii})+(\omega-1)^2P_{ii}(k-P_{ii})  = (\omega-1)^2(P_{ii}-P_{ii}^2) \\
         \iff & (n-1)(1+(\omega-1)P_{ii})+(\omega-1)(k-P_{ii}) +(\omega-1)^2(k-1)P_{ii} = 0 \\
         \iff & (\omega-1)(n-1+k(\omega-1)-\omega)P_{ii} = - (n-1+k(\omega-1)).
    \end{align*}
    Moreover, for $2 \leq k \leq n-2$ we have $\omega <0$ since
    \begin{align*}
        \sqrt{(n-k)k(n-1)}< (n-k)k &\iff n-1 < (n-k)k \\
        &\iff (n-k)k-n+1=(k-1)(n-k-1) > 0.
    \end{align*}
    So we find that \[(\omega-1)(n-1+k(\omega-1)-\omega) \; \; \text{ and } \; \; (n-1+k(\omega-1))\]
    cannot simultaneously both be $0$. 
    Thus, every diagonal entry $P_{ii}$ is the root of the same linear polynomial and therefore they are all equal. Since their sum is $k$, we deduce that $P_{ii}=\frac{k}{n}$.
    
    From the vanishing of all $2\times 2$ principal minors, we obtain that every value of $|P_{ij}|$ is the same for all $i \neq j$. 
    Since $P$ has rank $k$ and is positive semidefinite with constant diagonal $\frac{k}{n}$, there exists a matrix $S \in \RR^{k \times n}$ whose columns are unit vectors such that $P = \frac{k}{n}S^\top S$.
    
    We are left with proving that $SS^\top = \frac{n}{k}I_k$ holds. Let $A := \frac{k}{n}SS^\top -I_k$; our aim is to show that $A = 0$.
    Observe that $P^2 = P$ implies
    \[\frac{k}{n}S^\top (SS^\top)S = S^\top S \quad \iff \quad  S^\top AS=0.
    \]
    Let $v \in \RR^k$ be arbitrary. Since $S \in \RR^{k \times n}$ has full rank, there exists $u \in \RR^n$ with $v=Su$. We obtain
    \[ v^\top A v = u^\top S^\top ASu = u^\top 0 u = 0.\]
So indeed $SS^\top = \frac{n}{k}I_k$ must hold and $S$ is a real equiangular tight frame.
\end{proof}

\begin{remark}
Theorem \ref{thm: real etf and 2-locally psd} is closely related to the characterization of real equiangular tight frames via Seidel adjacency matrices \cite{Lemmens1973} (see also \cite[Theorem~4.1]{Waldron09}), i.e., matrices $Q \in \Sym_n$ with zero diagonal and all off-diagonal entries in $\{\pm 1\}$.
For $k < n$ a real equiangular tight frame $S \in \RR^{k \times n}$ exists if and only if there exists a Seidel adjacency matrix with exactly two distinct eigenvalues such that the smaller eigenvalue has multiplicity $n-k$.
More precisely, for a real equiangular tight frame $S \in \RR^{k \times n}$ the relation between the orthogonal projection matrix $P=\frac{k}{n}S^\top S$ and the Seidel adjacency matrix $Q$ is $S^\top S = I_n + \sqrt{\frac{n-k}{k(n-1)}}Q$ and so $P=\frac{k}{n}\left(I_n+\sqrt{\frac{n-k}{k(n-1)}}Q\right)$.

This indicates a connection between $\lambda(\S^{n,2})$ and spectral graph theory which we further examine in Section \ref{sec: spectral graph theory}.
\end{remark}

\section{Equivalent optimization problems for \texorpdfstring{$ \bd \lambda(\mathcal{S}^{n,d})$}{bd lambda Snd}}\label{section: main problem}

When a real equiangular tight frame does not exist, a natural question is how much the parameter $t$ must be increased from $\omega(n, k)$ so that the point $(1, \ldots, 1, t, \ldots, t)$ lies in $\lambda(\S^{n,2})$. In this section, we address the general version of this problem:

\begin{problem} \label{prob: minimal t}
For $2 \leq d \leq n - 2$ and $2 \leq k \leq n - 2$, find \[
t_{n,d,k} := \min\left\{ t \in \RR \mid v_k(n,t) = (\underbrace{1,\ldots,1}_{n-k},\underbrace{t,\ldots,t}_{k})\in \lambda(\S^{n,d})\right\}. 
\]
\end{problem}

Note that we already know the answer when $d \in \{1, n - 1, n\}$ or $k \in \{1, n - 1, n\}$ from \cite{blekherman2022hyperbolic}. Since a matrix in $\S^{n,d}$ can have at most $n-d$ negative eigenvalues \cite[Proposition~2]{blekherman2022sparse} the answer is $t_{n,d,k}=0$ if $d+k>n$.

This optimization problem has several equivalent formulations. We first formulate Problem \ref{prob: minimal t} as a polynomial optimization problem over the real Grassmannian in terms of squared Plücker coordinates  (or, equivalently, over the squared Grassmannian). Next, we provide an equivalent formulation in terms of the first principal angle between coordinate subspaces and the $t$-eigenspace.

Throughout Sections \ref{sec:5.1} and \ref{sec: first principal angle}, the dimension of the $t$-eigenspace is always denoted by $k$ and we consider $d$-locally psd matrices in $\Sym_n$. We also assume $t < 1$.
\begin{remark}\label{rem:d-locally psd and alpha}
Let $M \in \Sym_n$ have symmetric spectrum $(1,\dots,1,t,\dots,t)$. By the spectral theorem, $M$ can be expressed as $M=I_n-(1-t)P$, where $P$ is the orthogonal projection matrix onto the $t$-eigenspace of $M$. Denote the $t$-eigenspace by $V$. 

For $J \in \binom{[n]}{d}$, we have $M_J=I_d-(1-t)P_J$ with eigenvalues $1-(1-t)\alpha_{J,i}$, where $\alpha_{J, 1}, \ldots, \alpha_{J, d}$ are the eigenvalues of $P_J$.
So, $M \in \S^{n,d}$ is equivalent to $1-(1-t)\alpha_{J,i} \geq 0$ for all $J \in \binom{[n]}{d}$ and $1 \leq i \leq d$, which is again equivalent to 
\begin{align}
t \geq 1-\frac{1}{\alpha_V}    
\end{align} 
where $\alpha_V$ denotes the largest eigenvalue among all $d \times d$ principal submatrices of $P$.
\end{remark}
In particular, determining $t_{n,d,k}$ coincides with the problem of finding a $k$-dimensional subspace $V$ that minimizes $\alpha_V$. We present the following natural interpretations:
\begin{enumerate}
    \item Algebraically, the problem can be phrased as a polynomial optimization problem over the Grassmannian $\operatorname{Gr}(k,n)$ in its Plücker embedding. As it turns out, only squares of Plücker coordinates occur in this formulation, so it can be equivalently reformulated as a polynomial optimization problem over the squared Grassmannian (Section \ref{sec:5.1}).
    \item Geometrically, the goal is to find a $k$-dimensional subspace that is as far as possible from all $d$-dimensional coordinate subspaces, where the distance is measured in terms of the first principal angle (Section \ref{sec: first principal angle}). When $k = d$, we may also interpret this as a covering problem on $\Gr(k, n)$: we are looking for the smallest $\lambda$ so that balls centered at coordinate subspaces consisting of all subspaces with the first principal angle at most $\lambda$ with a given coordinate subspace cover the entire $\operatorname{Gr}(k,n)$.
    \item For $k=2$ the problem can be formulated as an optimal point configuration problem in the complex plane which is studied in \cite[Section~4]{acevedo2026nonconvexity}.
\end{enumerate}

\subsection{Polynomial optimization formulation over \texorpdfstring{$\Gr(k,n)$}{Grkn}}\label{sec:5.1}

We write $\mathbb{P}^m$ for the projective space of dimension $m$ over $\RR$. The real Grassmannian admits two equivalent embeddings, namely as a real projective variety and as an affine variety.

First, under the Plücker embedding the real Grassmannian has the structure of a \emph{projective variety} defined via the Plücker relations.
 
\begin{definition}
The \emph{Plücker embedding} of $\Gr(k,n)$ is the map $\iota : \operatorname{Gr}(k,n) \rightarrow \mathbb{P}^{\binom{n}k -1}$ defined as follows. For a $k$-dimensional subspace $L \subset \RR^n$, choose a basis $v_1,\dots,v_k$ and form the matrix
$ M = \begin{bmatrix} v_1 & v_2 & \cdots & v_k \end{bmatrix}^\top \in \RR^{k\times n}$.
Then $\iota(L) = ( \det M_I)_{I \in \binom{[n]}{k}}$. The scalars $\det M_I$ for $I \in \binom{[n]}{k}$ are the \emph{Plücker coordinates} of $L$.
\end{definition}

Alternatively, we may define the real Grassmannian as an \emph{affine variety}.
If the rows of $M \in \mathbb{R}^{k \times n}$ span $L\in \operatorname{Gr}(k,n)$, then the orthogonal projection matrix onto $L$ is $P := M^\top(MM^\top)^{-1}M$. Note that $P$ does not depend on the chosen basis of $L$. Thus, by identifying each linear subspace with its orthogonal projection matrix, we identify $\operatorname{Gr}(k,n)$ with the set of all matrices $P \in \Sym_n$ satisfying $P^2 = P$ and $\tr (P)=k$.

\begin{lemma}\label{lem: ratio is basis independent}
    For $L \in \operatorname{Gr}(k,n)$ with Plücker coordinates 
    \[
    (x_I)_{I \in \binom{[n]}{k}} \in \RR^{\binom{[n]}{k}},\]
    the ratios 
    \[\frac{x_I^2}{\sum_{J \in \binom{[n]}{k}}x_J^2}\] 
    do not depend on the choice of the basis of $L$. In other words, the ratios do not depend on the representation of the elements from $\mathbb{P}^{\binom{n}{k}-1}$.
\end{lemma}
\begin{proof}
    Let $L \in \Gr(k,n)$ and suppose $M \in \RR^{k \times n}$ and $M' \in \RR^{k\times n}$ are two matrices with row space $L$. Then there exists an invertible matrix $S\in \operatorname{GL}_k(\RR)$ with $M=SM'$. Let $x_J = \det(M_J)$ and $y_J = \det(M'_J)$ denote their respective Plücker coordinates for $J \in \binom{[n]}{k}$. 
    We find \[x_J = \det( M_J ) = \det ((SM')_J)= \det (SM'_J) = \det (S) \det(M'_J) = \det (S) y_J\]
    and observe that the ratios indeed do not depend on the choice of the basis of $L$.
\end{proof}

For integers $1 \leq k < n$ and real numbers $\lambda \neq \mu$, let $A \in \operatorname{Sym}_n$ with \[A \sim \diag\{\underbrace{\lambda,\ldots,\lambda}_{n-k},\underbrace{\mu,\ldots,\mu}_{k}\}.\] 
Let $P \in \Sym_n$ denote the orthogonal projection matrix onto the $\mu$-eigenspace of $A$, so that we may write $A=\lambda I_n+(\mu-\lambda)P$.
For $1 \leq i \leq n$ and $S \in \binom{[n]}{i}$ we aim to express the principal minor $\det(A_S)$ of $A$ in terms of the Plücker coordinates $(x_J)_J$ of the $\mu$-eigenspace of $A$.
Let
\[
W := \sum_{J \in \binom{[n]}{k}} x_J^2.
\]
We have
\[ \det(A_S) = \det(\lambda I_i+(\mu-\lambda)P_S) = \prod_{\vartheta \in \operatorname{Spec}(P_S)} (\lambda+(\mu-\lambda)\vartheta) =\sum_{j=0}^i \lambda^{i-j}(\mu-\lambda)^j e_j(P_S),\]
where $e_j(P_S)$ denotes the evaluation of the $j$-th elementary symmetric polynomial in the eigenvalues of $P_S$.    
Note that the last equality follows from Vieta's formulas and the fact that the elementary symmetric polynomials are homogeneous.
Recall that 
\[
e_j(P_S) = \sum_{J \in \binom{S}{j}}\det(P_J)\]
and for nonnegative integers $q>p$ we use the convention $\binom{p}{q}=0$.

The following lemma generalizes \cite[Lemma~3.1]{devriendt2025two}, which considers $k \times k$ principal minors of $P$, where $k = \operatorname{rank}(P)$.
\begin{lemma} \label{lem: minors of projection matrix in Plücker coordinates}
Let $L \in \operatorname{Gr}(k,n)$ and let $P \in \Sym_n$ be the orthogonal projection matrix onto $L$ and $(x_J)_J$ be the Plücker coordinates of $L$.
For integers $1 \leq i,j \leq n$ and $S \in \binom{[n]}{i}$, we have
\begin{align*}
 W\cdot \det(P_S)  =  \sum_{J \in \binom{[n]}{k}, S \subset J} x_J^2 \quad \text{ and } \quad 
 W\cdot e_j(P_S)  =  \sum_{J \in \binom{[n]}{k}} \binom{\mid J \cap S \mid }{j} x_J^2.
\end{align*}    
\end{lemma}

\begin{proof}
Observe that the second identity is an immediate consequence of the first identity, so it suffices to prove only the first. The ratio $\frac{x_J^2}{W}$ is independent of the choice of the basis of $L$ by Lemma \ref{lem: ratio is basis independent}.
    Thus, we may assume $x_J=\det(Z_J)$ for a matrix $Z \in \RR^{k \times n}$ with orthonormal rows. Then
    \[P = Z^\top(ZZ^\top)^{-1}Z = Z^\top I_kZ= Z^\top Z\] and \[ W=\sum_{J \in \binom{[n]}{k}}x_J^2 = \det(ZZ^\top)=\det(I_k)=1, \] where the second equality follows from the Cauchy-Binet formula \cite[Lemma~A.1~(c)]{Caracciolo}.
    We extend $Z \in \RR^{k \times n}$ to an orthogonal matrix 
    \[
    Q = \begin{bmatrix}
        Z \\
        V
    \end{bmatrix}\in \RR^{n \times n}
    \]
    by appending the rows of a suitable matrix $V \in \RR^{(n-k) \times n}$. Since $Q$ is orthogonal, we have $Q^{-1}=Q^\top$ and $\det(Q) \in \{\pm 1\}$. For index sets $I, J \subset [n]$ of size $k$ let $Q_{I,J} \in \RR^{k \times k}$ denote the submatrix of $Q$ whose rows are indexed by $I$ and whose columns are indexed by $J$. For a set $K \subset [n]$ we write $K'=[n] \setminus K$ for its set-theoretic complement in $[n]$. 
    Using Jacobi's complementary minor formula \cite[Lemma~A.1~(e)]{Caracciolo} we obtain
    \[ \det (Q_{I,J}) = \varepsilon \det(Q) \det((Q^{-1})_{J',I'}) = \varepsilon \det(Q) \det((Q^\top)_{J',I'})=\varepsilon \det(Q)\det(Q_{I',J'}) \]
    for some $\varepsilon \in \{\pm 1\}$. Now, we choose $I=\{1,\ldots,k\}$ for which $Z_J = Q_{I,J}$ and $V_{J'}=Q_{I',J'}$ holds. Thus we have 
    \[ \det (Z_J)^2 = \det(V_{J'})^2.\]
    From the Cauchy-Binet formula we obtain
    \[ \det (V_{S'}V_{S'}^\top)  = \sum_{K \subset S', \mid K \mid = n-k} \det(V_K)^2 =  \sum_{K \subset S', \mid K \mid = n-k} \det(Z_{K'})^2 = \sum_{J \in \binom{[n]}{k}, S \subset J} \det (Z_J)^2,\]
    where the last equality follows from $K \subset S'$ being equivalent to $S \subset K'$, and since $ |K'|=k$ if $| K | = n-k$.
    
    Since $VV^\top = I_{n-k}$ we obtain $V_SV_S^\top +V_{S'}V_{S'}^\top = I_{n-k} $. Moreover, since $Z^\top Z+V^\top V = I_n$ we obtain $Z_S^\top Z_S +V_S^\top V_S = I_i$. 
    We can use that $P_S = Z_S^\top Z_S$ holds and obtain
    \[ \det (P_S) = \det (Z_S^\top Z_S) = \det (I_i-V_S^\top V_S) = \det (I_{n-k}-V_SV_S^\top) = \det (V_{S'}V_{S'}^\top),\]
    where the third equality follows from the Weinstein-Aronszajn identity \cite[Proposition~11]{Chervov}.
\end{proof}

We now formulate any principal minor of $A = \lambda I_n+(\mu-\lambda)P$ as a polynomial with coefficients $\lambda^\ell \mu^q$ in squared Plücker coordinates of the row space of $P$, considered as an element in $\Gr(k,n)$. 
\begin{corollary} \label{cor: principal minors in Plücker coordinates}
Let $A \sim \diag\{\lambda,\ldots,\lambda,\mu,\ldots,\mu\}$ and let $(x_J)_J$ be the Plücker coordinates of the $k$-dimensional eigenspace of $\mu$. Then for $i \in [n]$ and $K \in \binom{[n]}{i}$ we have 
\[  W\cdot \det(A_K) \; = \; \sum_{I \in \binom{[n]}{k}}  \lambda^{i-\mid I \cap K \mid}\mu^{\mid I \cap K \mid} x_I^2.\]
\end{corollary}
\begin{proof}
\begin{align*}
 W\cdot \det(A_K) & = \sum_{j=0}^i \lambda^{i-j}(\mu-\lambda)^j W e_j(P_K)\\
& = \sum_{j=0}^i\lambda^{i-j}(\mu-\lambda)^j  \sum_{I \in \binom{[n]}{k}} \binom{\mid I \cap K \mid }{j} x_I^2 \\
 & = \sum_{I \in \binom{[n]}{k}}x_I^2\left( \lambda^{i-\mid I \cap K \mid } \sum_{j=0}^i \binom{\mid I \cap K \mid}{j}\lambda^{\mid I \cap K \mid - j}(\mu-\lambda)^j \right) \\
 & = \sum_{I \in \binom{[n]}{k}}x_I^2 \lambda^{i-\mid I \cap K \mid } (\lambda+\mu-\lambda)^{\mid I \cap K \mid} \\
 & = \sum_{I \in \binom{[n]}{k}} x_I^2 \lambda^{i-\mid I \cap K \mid}\mu^{\mid I \cap K \mid}. \qedhere
\end{align*}
\end{proof}

\begin{example}
    Let $A \in \Sym_n$ be similar to the diagonal matrix $\diag\{\lambda,\ldots,\lambda,\mu,\mu\}$ with eigenvalues $\lambda \neq \mu \in \RR$ and let $(x_{\{i,j\}})_{1 \leq i < j \leq n}$ denote the Plücker coordinates of the eigenspace of $A$ associated with $\mu$. Then the following identity holds:
\[W \cdot \det (A_{\{i,j\}}) = \left(\sum_{\ell<m \in[n]\setminus \{i,j\}}x_{\{\ell,m\}}^2\right)\lambda^2+\left(\sum_{\ 1\leq \ell< m \leq n, \ |\{\ell,m\} \cap \{i,j\}| = 1}x_{\{\ell,m\}}^2\right)\lambda\mu + x_{\{i,j\}}^2 \mu^2, \]
where $W=\sum_{1 \leq \ell < m \leq n}x_ {\{\ell,m\}}^2.$
\end{example}
We conclude that Problem \ref{prob: minimal t} can be reformulated as follows.
\begin{problem}\label{prob: real grassmannian}
 Let $ n \geq 4$, $2 \leq d \leq n-2$, and $2 \leq k \leq n - 2$. Determine the minimum value of $t \in \mathbb{R}$ such that there exist real numbers
$(x_J)_{J \in \binom{[n]}{k}}$ satisfying the following constraints:
\begin{align*}
    \sum_{J \in \binom{[n]}{k}}x_J^2 t^{|J \cap K|} &  \geq 0, && \forall \, 1 \leq p \leq d\; \forall \, K \in \binom{[n]}{p} , \\
     \sum_{l=1, j_l \not \in I}^{k+1} (-1)^l (-1)^{\sigma_{I,j_l}}x_{\{j_l\}\cup I}x_{J \setminus \{j_l\}} & =0,  &&  \forall \, I \in \binom{[n]}{k-1}, \;J = \{j_1 < \cdots < j_{k+1}\} \in \binom{[n]}{k+1}, \\
     \sum_{J \in \binom{[n]}{k}}x_{J}^2 & = 1,
\end{align*}
where $\sigma_{\{i_1,\ldots,i_{k-1}\},j_l}$ is the minimal number of transpositions needed to sort the integers $i_1< \cdots < i_{k-1}, j_l $ increasingly.  
\end{problem}

\begin{example} \label{ex: Plucker coordinate formulation for $d=k=2$}
    For $d=k=2$ the constraints are the following: 
    \begin{align*}
\sum_{\substack{1 \le \ell < m \le n \\ i \notin \{\ell,m\}}} x_{\{\ell,m\}}^2
\;+\;
t \sum_{j \in [n]\setminus\{i\}} x_{\{i,j\}}^2
&\;\ge 0,
&& \forall\, i \in [n],  \\
\sum_{\substack{1 \le \ell < m \le n \\  \{\ell,m\} \cap \{i,j\}  = \emptyset}} x_{\{\ell,m\}}^2
\;+\;
t \!\!\!\sum_{\substack{1 \le \ell < m \le n \\ | \{\ell,m\} \cap \{i,j\} | = 1}} x_{\{\ell,m\}}^2
\;+\;
t^2 x_{\{i,j\}}^2
&\;\ge 0,
&& \forall\, 1 \le i < j \le n, \\
\sum_{l=1, j_l \neq i}^3 (-1)^{l+\sigma_{\{i\},\{j_l\}}}\, x_{\{i,j_l\}}\,
x_{\{j_1,j_2,j_3\}\setminus\{j_l\}}
&= 0,
&& \forall\, i \in [n],\;
1 \le j_1 < j_2 < j_3 \le n,
\\
     \sum_{1 \leq \ell < m \leq n}x_{\{\ell,m\}}^2 & \;= 1.
\end{align*}
For $n=4$, the third family of constraints simplifies to the single equality constraint 
\[
x_{\{1,2\}}x_{\{3,4\}}-x_{\{1,3\}}x_{\{2,4\}}+x_{\{1,4\}}x_{\{2,3\}}=0.\]
\end{example}

Another equivalent formulation can be stated in terms of the \emph{squared Grassmannian}, introduced recently in \cite{AlAhmadieh,devriendt2025two}.
\begin{definition}
    The \emph{squared Grassmannian} $\operatorname{sGr}(k,n)$ is the image of the Grassmannian 
    \[\operatorname{Gr}(k,n) \subset \mathbb{P}^{\binom{n}{k}-1}\] in its Plücker embedding under the map \[ \operatorname{Gr}(k,n) \to\mathbb{P}^{\binom{n}{k}-1}, (x_I)_I \mapsto (x_I^2)_I.\]
\end{definition}
A formula for the degree and the dimension of the squared Grassmannian is given in \cite{devriendt2025two}.
Since only squares of Plücker coordinates appear in the inequalities in Problem \ref{prob: real grassmannian}, the problem can be reformulated over the squared Grassmannian as follows.

\begin{problem}\label{prob:squared grassmannian}
    Let $n \geq 4$, $2 \leq k \leq n-2$ and $2 \leq d \leq n - 2$. Determine the minimum value of $t \in \RR$ such that there exists $y=(y_J)_{J \in \binom{[n]}{k}} \in \operatorname{sGr}(k,n)$ satisfying
    \begin{align*}
         \sum_{J \in \binom{[n]}{k}}t^{|J \cap K|} y_J \geq 0,  \quad \forall K \in \binom{[n]}{p} ~ \forall ~1 \leq p \leq d, \qquad y_J \geq 0, \qquad \text{and} \qquad \sum_{J \in \binom{[n]}{k}} y_J =1. &
    \end{align*}
\end{problem}

For a fixed $t$, the constraints in Problem \ref{prob:squared grassmannian} are linear in the variables $y$. So the question of whether $v_k(n,t)$ lies in $\lambda(\S^{n,d})$ actually corresponds to deciding whether a polyhedron intersects the squared Grassmannian.
For $k=2$ and $n \leq 5$, the squared Grassmannian is generated by quartics \cite[Example~3.6]{devriendt2025two}. For general $n \geq k \geq 2$ the squared Grassmannian is set-theoretically defined by quartics \cite[Corollary~6.4]{AlAhmadieh}.

Using the formulations given by Problems \ref{prob: real grassmannian} and \ref{prob:squared grassmannian}, we solve some small cases of Problem \ref{prob: minimal t}. The following table summarizes our results, including both previously known results and new results obtained by these formulations.

\begin{center}
\begin{table}[htbp]
    \caption{Optimal values of Problem \ref{prob: minimal t} for $n \leq 6$, alongside a description of how they were proven optimal. Highlighted in green are the new values established via the reformulations of Problems \ref{prob: real grassmannian} and \ref{prob:squared grassmannian}; highlighted in yellow are values derived from Lemma \ref{lem: duality} and their preceding values within the table.} 
    \label{table: optimal values}
    \begin{tabular}{|c|c|c|c|}
         \hline
         $(n, d, k)$ & $t_{n, d, k}$ & Proof method & Reference \\
         \hline
         $(4, 2, 2)$ & $2\sqrt2 - 3$ & Basic semialgebraic description of $\lambda(\S^{4, 2})$ & \cite[Theorem~2.6]{acevedo2026nonconvexity}\\
         \hline
         $(5, 2, 2)$ & \cellcolor{green!30} $-2/5$ & Pl\"ucker coordinate inequalities & Theorem \ref{thm: house optimality} \\
         \hline
         $(5, 3, 2)$ & $(5\sqrt5 - 13)/22$ & Optimality of regular $n$-gon & \cite[Corollary~4.16]{acevedo2026nonconvexity} \\
         \hline
         $(5, 2, 3)$ & \cellcolor{yellow!30} $(5\sqrt5 - 13)/22$ & Dual case of $(n, d, k) = (5, 3, 2)$ & Lemma \ref{lem: duality} \\
         \hline
         $(6, 2, 2)$ & \cellcolor{green!30} $-2/3$ & Pl\"ucker coordinate inequalities & Theorem \ref{thm: 3-4 rectangle optimality} \\
         \hline
         $(6, 2, 3)$ & $(\sqrt5 - 3)/2$ & Existence of real ETF & Theorem \ref{thm: real etf and 2-locally psd} \\
         \hline
         $(6, 3, 2)$ & \cellcolor{green!30}  $\sqrt3 - 2$ & Pl\"ucker coordinate inequalities & Theorem \ref{thm: doubled triangle optimality} \\
         \hline
         $(6, 3, 3)$ & \cellcolor{green!30}  $4\sqrt5 - 9$ & Pl\"ucker coordinate inequalities & Theorem \ref{thm: icosahedral etf optimality} \\
         \hline
         $(6, 4, 2)$ & $(6\sqrt3 - 11)/13$ & Optimality of regular $n$-gon & \cite[Corollary~4.16]{acevedo2026nonconvexity} \\
         \hline
         $(6, 2, 4)$ & \cellcolor{yellow!30} $(6\sqrt3 - 11)/13$ & Dual case of $(n, d, k) = (6, 4, 2)$ & Lemma \ref{lem: duality} \\
         \hline
    \end{tabular}
\end{table}
\end{center}

We first state a duality lemma relating the values $t_{n, d, k}$ and $t_{n, k, d}$ when $d + k = n$.

\begin{lemma} \label{lem: duality}
If $2 \leq d, k \leq n - 2$ satisfy $d + k = n$, then $ t_{n, d, k} = t_{n, k, d}$.
\end{lemma}

\begin{proof}
Let $t < 1$ be such that it is a feasible value for the optimization problem of $t_{n, d, k}$, i.e. $v_k(n, t) \in \lambda(\S^{n, d})$. Following the notation of Remark \ref{rem:d-locally psd and alpha}, we may write a matrix $A \in \S^{n, d}$ attaining the symmetric spectrum $v_k(n, t)$ as $A = I_n - (1 - t)P$, where
\[
P = U^\top U, \quad U \in \RR^{k \times n}, \quad UU^\top = I_k.
\]

Now consider $B = I_n - (1 - t)(I_n - P)$. We claim that $B$ is $k$-locally psd. Indeed, let $J \in \binom{[n]}{k}$. By orthogonality of the rows of $U$, we have $U_J U_J^\top + U_{J^c} U_{J^c}^\top = I_k$, so $B_J = I_k - (1 - t)(I_k - U_J^\top U_J)$ has the same eigenvalues as
\[
I_k - (1 - t)(I_k - U_J U_J^\top) = I_k - (1 - t)U_{J^c} U_{J^c}^\top
\]
and
\[
A_{J^c} = I_d - (1 - t)U_{J^c}^\top U_{J^c}.
\]
Since $U_{J^c} U_{J^c}^\top$ and $U_{J^c}^\top U_{J^c}$ have the same nonzero eigenvalues, this means that $B_J$ and $A_{J^c}$ have the same eigenvalues except possibly the eigenvalue 1. Since $A_{J^c}$ is a $d \times d$ principal submatrix of $A$, it is psd, so all its eigenvalues are nonnegative. Thus, $B_J$ also has all nonnegative eigenvalues and hence is also psd. Since $J \in \binom{[n]}{k}$ was arbitrary, we conclude that $B$ is $k$-locally psd. 

We also see that $B = (1 + t)I_n - A$, so a symmetric spectrum of $B$ is given as $v_d(n, t)$. Thus, $t$ is a feasible value for the optimization problem of $t_{n, k, d}$ and we have $t_{n, k, d} \leq t_{n, d, k}$. Swapping the roles of $k$ and $d$ gives the reverse inequality, so we have equality.
\end{proof}

We now provide an argument for certifying the optimal value of $t_{n, d, k}$ using the Pl\"ucker coordinate inequalities. The main idea is showing that, for the optimal value $t$ for $t_{n, d, k}$, the matrix $I_n - (1 - t)P$ is never $d$-locally positive definite for any rank-$k$ orthogonal projection matrix $P$. We state this explicitly for $(n, d, k) = (5, 2, 2)$ in Proposition \ref{prop: positive definite nonexistence 5,2,2}; an analogous statement holds for the other rows in Table \ref{table: optimal values} whose optimal values are highlighted in green.

\begin{proposition} \label{prop: positive definite nonexistence 5,2,2}
If $P \in \RR^{5 \times 5}$ is a rank-2 orthogonal projection matrix, then $I_5 - \frac75P$ is not 2-locally positive definite, i.e. at least one $2 \times 2$ principal submatrix of $I_5 - \frac75P$ fails to be positive definite.
\end{proposition}

The full details of the proof involves the constructions of a particular $10 \times 10$ matrix with all positive entries and an exact polynomial certificate with 34,793 monomials and rational coefficients. This polynomial was found computationally by a combination of numerical optimization, moment-SOS relaxations, and LP searches with symmetry reduction. Here we omit the details and give a sketch of the proof. The computational certificates and verification scripts can be found at \cite{lee2026locally}.

\begin{proof}[Sketch of proof]
By way of contradiction, suppose every principal $2 \times 2$ submatrix of $I_5 - \frac75P$ is positive definite. In terms of Pl\"ucker coordinates, this corresponds to the constraints in Problem \ref{prob: real grassmannian} for $t = -\frac25$, with inequalities in the first family made strict.

Putting $y_{\{i, j\}} = x_{\{i, j\}}^2$, we first present an invertible change of variables $y = Tw$, where $T \in \RR^{10 \times 10}$ and $w \in \RR^{10}$ both have all positive entries. The matrix $T$ is described in \cite{lee2026locally}. This implies that $y_{\{i, j\}} > 0$, so each Pl\"ucker coordinate $x_{\{i, j\}}$ is nonzero. For each pair of indices $i < j$, we assume without loss that $x_{\{i, j\}} > 0$ by changing signs and permuting the ambient coordinates. 

For each quadruple of indices $Q = (i, j, \ell, m)$ with $i < j < \ell < m$, we define
\begin{align*}
H_Q(y) &= y_{\{i, \ell\}}y_{\{j, m\}} - y_{\{i, j\}}y_{\{\ell, m\}} - y_{\{i, m\}}y_{\{j, \ell\}}, \\
F_Q(y) &= H_Q(y)^2 - 4y_{\{i, j\}}y_{\{\ell, m\}}y_{\{i, m\}}y_{\{j, \ell\}}.
\end{align*}
The Pl\"ucker relations and positivity of each $x_{\{i, j\}}$ imply that $H_Q(y) > 0$ and $F_Q(y) = 0$.

Now we supply exact polynomials $S, \Lambda_Q, R_Q$ satisfying the identity
\[
S(w) + \sum_{Q \in \binom{[5]}{4}} \Lambda_Q(w)H_Q(Tw) + \sum_{Q \in \binom{[5]}{4}} R_Q(w) F_Q(Tw) \equiv 0,
\]
where $S$ is nonzero and every coefficient of $S$ and each $\Lambda_Q$ is positive. Evaluating at the hypothetical solution, the last sum vanishes and the middle sum is nonnegative; however, since $w > 0$, we have $S(w) > 0$, so the left-hand side is strictly positive, a contradiction.
\end{proof}

\begin{theorem} \label{thm: house optimality}
We have $t_{5, 2, 2} = -\frac25$, i.e., there exists $A \in \S^{5, 2}$ with symmetric spectrum $(1, 1, 1, t, t)$ if and only if $t \geq -\frac25$. Moreover, in the notation of Remark \ref{rem:d-locally psd and alpha}, $t = -\frac25$ is achieved by $P = U^\top U$, where $U$ is the $2 \times 5$ matrix with orthonormal rows whose squared column vectors are the rescaled sides of the house as described in \cite[Conjecture~5.3]{acevedo2026nonconvexity}.
\end{theorem}

\begin{proof}
Sufficiency of $t \geq -\frac25$ follows from the house construction in \cite[Conjecture~5.3]{acevedo2026nonconvexity} and star-shapedness with respect to $\RR_{\geq 0}^5$ of $\lambda(\S^{5, 2})$. To see necessity, suppose $A\in \S^{5,2}$ has spectrum $(1, 1, 1, t, t)$ with $t < -\frac25$. There is a rank-2 orthogonal projection $P$ such that $A = I_5 - (1 - t)P$. Let
\[
c = \frac{7}{5(1 - t)} \in (0, 1)
\]
and
\[
B = cA + (1 - c)I_5 = I_5 - \frac75P.
\]
For every $J \in \binom{[5]}{2}$, we have
\[
B_J = cA_J + (1 - c)I_2 \succ 0,
\]
so it follows that $I_5 - \frac75P$ is 2-locally positive definite, contradicting Proposition \ref{prop: positive definite nonexistence 5,2,2}.
\end{proof}

We also state the results for $(n, d, k) \in \{(6, 2, 2), (6, 3, 2), (6, 3, 3)\}$, although we omit their proofs and refer to \cite{lee2026locally} for their verifications.

\begin{theorem} \label{thm: 3-4 rectangle optimality} We have $t_{6, 2, 2} = -\frac23$ achieved by $P = U^\top U$, where the columns of $U \in \RR^{2 \times 6}$ form a rescaled 3-4 rectangle as described in \cite[Conjecture~5.4]{acevedo2026nonconvexity}.
\end{theorem}

\begin{theorem} \label{thm: doubled triangle optimality} We have $t_{6, 3, 2} = \sqrt3 - 2$ achieved by $P = U^\top U$, where the columns of $U \in \RR^{2 \times 6}$ form a ``doubled triangle":
\[
U = \frac{\sqrt3}6\begin{bmatrix}
2 & 2 & 1 & 1 & -1 & -1 \\
0 & 0 & \sqrt3 & \sqrt3 & \sqrt3 & \sqrt3
\end{bmatrix}.
\]
\end{theorem}

\begin{theorem} \label{thm: icosahedral etf optimality} We have $t_{6, 3, 3} = 4\sqrt5 - 9$ achieved by $P = U^\top U$, where $U \in \RR^{3 \times 6}$ is the icosahedral ETF given in \eqref{eq: icosahedral etf} scaled by $\frac{1}{\sqrt2}$.
\end{theorem}

\begin{remark}
All computations for Theorems \ref{thm: house optimality} through \ref{thm: icosahedral etf optimality} were carried out in exact rational arithmetic. For $t_{6, 3, 2}$ and $t_{6, 3, 3}$, whose optimal values are irrational numbers, the computations were performed in $\QQ(\sqrt{3})$ and $\QQ(\sqrt{5})$ respectively with symbolic computation.
\end{remark}

\begin{remark}
Theorem \ref{thm: house optimality} answers \cite[Conjecture~5.3]{acevedo2026nonconvexity} affirmatively, and Theorem \ref{thm: 3-4 rectangle optimality} proves \cite[Conjecture~5.4]{acevedo2026nonconvexity} for $n = 6$.
\end{remark}

\begin{remark}
The optimizer $U \in \RR^{3 \times 6}$ for $t_{6, 3, 3}$ in Theorem \ref{thm: icosahedral etf optimality} is also an optimizer for $t_{6, 2, 3}$, as established by Theorem \ref{thm: real etf and 2-locally psd}. This is in contrast to the optimizers for $t_{5, 2, 2}$ and $t_{5, 3, 2}$ being distinct (the house vs. regular pentagon).
\end{remark}

\subsection{First principal angle formulation}\label{sec: first principal angle}
Principal angles generalize the notion of angles between lines or planes. For each pair of linear subspaces $U, V \subset \RR^n$ of dimensions $m$ and $l$ respectively, there exists an associated sequence of $r = \min \{m,l\}$ angles $0 \leq \theta_1 \leq \cdots \leq \theta_r \leq \frac{\pi}{2}$ which measure the relative position, orientation, and distance between $U$ and $V$ \cite{ye2016schubert}. The angles $\theta_i$ are called the \emph{principal angles} between $U$ and $V$ and are defined as follows. The \emph{first principal angle} is
\[ \theta_1 := \arccos \left( \max_{u \in U, v \in V, \|u\|=\|v\|=1} \langle u,v\rangle \right) \]
and for $2 \leq j \leq r$ the remaining principal angles are defined inductively as
\[ \theta_j := \arccos \left( \max_{u \in U, v \in V, \|u\|=\|v\|=1, u \perp u_i, v \perp v_i, 1 \leq i < j} \langle u,v\rangle \right), \]
where $(u_i,v_i) \in U \times V$ are pairs of unit vectors attaining the maximum in the definition of the principal angle $\theta_i$.

Write $D_k(t) = \diag\{1, \ldots, 1, t, \ldots, t\}$, where $1$ has multiplicity $n-k$ and $t$ has multiplicity $k$, and set $D_k(1) := I_n$.
By Remark \ref{rem:d-locally psd and alpha}, finding the minimal $t$ for which there exists a $d$-locally psd matrix $M \sim D_k(t)$ is equivalent to the following problem. 
\begin{problem}\label{prob: min alpha u}
    Find $\a_{n,d,k}:=\min\{\a_U\, |\, U\in\Gr(k,n)\}$.
\end{problem}
Note that $t_{n,d,k} = 1 -\frac{1}{\alpha_{n,d,k}}$.

Now we reformulate Problem \ref{prob: min alpha u} in terms of the first principal angle between the $t$-eigenspace of a $d$-locally psd matrix $M \sim D_k(t)$ and the coordinate subspaces of $\mathbb{R}^n$.
Let $V$ be the $t$-eigenspace associated with $M$, and let $A \in \mathbb{R}^{k \times n}$ be a matrix whose rows $\{v_1, \dots, v_k\}$ constitute an orthonormal basis for $V$, such that $P = A^\top A$ is the orthogonal projection matrix onto $V$.
For each $J\in\binom{[n]}{d}$, let $B_J$ denote the $d\times n$ matrix whose rows are the standard basis vectors $\mathcal{B}_J =\{e_j\in\RR^n:j\in J\}$ ordered increasingly.
The $k \times d$ submatrix of $A$ consisting of columns indexed by $J$ is given by $A_J = A B_J^\top$, and the corresponding principal submatrix of $P$ is $P_J = A_J^\top A_J$. 
By construction, 
\begin{align*} 
\alpha_V = \max_{J \in \binom{[n]}{d}} \lVert P_J \rVert_2
\end{align*}
is the maximal singular value among all $d \times d$ principal submatrices of $P$.

Let $\theta_J$ be the first principal angle between $V$ and the coordinate subspace $E_J$ that is spanned by $\mathcal{B}_J$. If $v\in V$ and $w\in E_J$ are unit vectors, then they can be written as $v=A^\top x$ and $w=B_J^\top y$ for some $x \in \RR^k$ and $y\in\RR^d$ with $\|x\|=\|y\|=1$ (since $A^\top$ and $B_J^\top$ have orthonormal columns). It follows that
\begin{align*}
\langle v,w\rangle=\langle A^\top x,B_J^\top y\rangle=\langle x,AB_J^\top y\rangle=\langle x, A_Jy\rangle,
\end{align*}
which implies
\begin{align*}
\cos\theta_J&=\max\{\langle v,w\rangle: v\in V,w\in E_J, \|v\|=\|w\|=1\}\\
&=\max\{\langle x,A_J y\rangle: x \in \RR^k,y\in\RR^d, \|x\|=\|y\|=1\}\\
&= \lVert A_J \rVert_2,
\end{align*}
the largest singular value of $A_J$. Thus $\sqrt{\|P_J\|_2} = \cos (\theta_J)$
and so
\[
\a_V=\max_{J\in\binom{[n]}{d}}\cos^2\theta_J.
\] 

Since the angles $\theta_J$ are the first principal angles of a $k$-dimensional subspace $V\subset\RR^n$ with respect to each $d$-dimensional coordinate subspace $E_J\subset\RR^n$, we get
\begin{align*}
  \a_{n,d,k}=\min_{V\in\Gr(k,n)}\max_{J\in\binom{[n]}{d}}\cos^2\theta_J~.   
\end{align*}
Hence, if we let
\[
\theta_V =\min_{J\in\binom{[n]}{d}}\theta_J,
\]
then 
\[
\a_{n,d,k}=\min_{V\in\Gr(k,n)}\cos^2\theta_V.
\]
Minimizing $\cos^2\theta_V$ is equivalent to maximizing $\theta_V$, i.e., we want to find 
\[
\theta_{n,d,k}:=\max_{V\in\Gr(k,n)}\theta_V.
\]
Summarizing the above discussion, we arrive at this reformulation of Problem \ref{prob: minimal t}:
\begin{problem} \label{prob: best subspace}
Determine a $k$-dimensional subspace $V$ of $\mathbb{R}^n$ for which the smallest of the first principal angles between $V$ and the $d$-dimensional coordinate subspaces of $\RR^n$ is as large as possible.
\end{problem}
Note that $\alpha_{n,d,k}=\cos^2 \theta_{n,d,k}$.
For $(n, d, k) = (4, 2, 2)$, we can explicitly solve this optimization problem.

\begin{proposition}\label{prop: first principal angle for n=4}
    We have $\theta_{4,2,2} = \frac{\pi}{8}$ and $\alpha_{4,2,2} = \frac{1}{4}(2+\sqrt{2})$.
\end{proposition}
\begin{proof}
    The key insight is that $\Gr(2,4)$ can be identified with the quotient space $\left(\mathbb{S}^2 \times \mathbb{S}^2\right)/ \{ \pm 1\}$, with an explicit map given in \cite[Theorem 4.1 and (4.1)]{conway1996packing}.  Any plane in $\Gr (2,4)$ can be represented by an element in $ \mathbb{S}^2 \times \mathbb{S}^2$, where the pairs $\pm(l,r)$ correspond to the same plane: if $V \in \Gr(2,4)$ is spanned by the orthonormal vectors $u,v \in \RR^4$, then the map is given as
    \begin{align*}
    V \mapsto   & \left((  u_2 v_1 -  u_1 v_2 +  u_4 v_3 -  u_3 v_4, 
 u_3 v_1 -  u_4 v_2 -  u_1 v_3 +  u_2 v_4, 
 u_4 v_1 +  u_3 v_2 - u_2 v_3 - u_1 v_4 ), \right. \\
 & \left. (u_2 v_1 - u_1 v_2 - u_4 v_3 + u_3 v_4, 
u_3 v_1 + u_4 v_2 - u_1 v_3 - u_2 v_4, 
u_4 v_1 - u_3 v_2 + u_2 v_3 - u_1 v_4)\right).   
    \end{align*}
    
    Let $P,Q \in \Gr(2,4)$ be represented by $\pm (l,r)$ and $\pm (l',r')$, respectively, and denote by 
    \[ \phi = \arccos (\langle l, l' \rangle), \quad  \psi = \arccos(\langle r, r'\rangle)\]
    the angles between $l$ and $l'$, and $r$ and $r'$ respectively. If necessary, we replace $(\phi, \psi)$ by $(\pi- \phi, \pi - \psi)$ so that $0 \leq \phi+\psi \leq \pi$. The first principal angle between $P$ and $Q$ is \[ \theta_1 = \frac{|\phi-\psi|}2.\]

A straightforward calculation shows that the six coordinate planes $E_J \in \Gr(2,4)$ for $J \in \binom{[4]}{2}$ can be identified with the pairs of standard basis vectors
\[ \pm (e_i,e_i) \quad \text{and} \quad \pm (e_i,-e_i)\]
for $1 \leq i \leq 3$. 

Let $(l,r) \in \mathbb{S}^2 \times \mathbb{S}^2$. Since we are interested only in the values of $\langle l, \pm e_i \rangle$ and  $\langle r, \pm e_i \rangle$ we may assume that $l,r \geq 0$.
For each $1 \leq i \leq 3$, call the angles between $l$ (resp. $r$) and the $i$-th coordinate axis $\lambda_i$ (resp. $\rho_i$).
We first show that 
\[\min_{1 \leq i \leq 3} |\lambda_i- \rho_i| \leq \frac{\pi}{4}\]
and later prove that the bound is attained.

Suppose that $|\lambda_i-\rho_i| > \frac{\pi}{4}$ for all $1 \leq i \leq 3$. Then $\max\{\lambda_i,\rho_i\}>\frac{\pi}4$ for every $1 \leq i \leq 3$ and hence at least two $\lambda_i$'s or at least two $\rho_i$'s are larger than $\frac{\pi}4$. Without loss of generality suppose $\lambda_1$ and $\lambda_2$ are larger than $\frac{\pi}4$. Since $|\lambda_1-\rho_1|>\frac{\pi}4$ and $|\lambda_2-\rho_2|>\frac{\pi}4$,  both $\rho_1$ and $\rho_2$ are less than $\frac{\pi}4$ (because all these angles lie in the interval $[0,\frac{\pi}2]$). 
Thus $\cos^2\rho_1+\cos^2\rho_2>1$, which contradicts the \emph{direction cosines} identity
\[
\cos^2\rho_1+\cos^2\rho_2+\cos^2\rho_3=1.
\]
Finally, we note that $\theta_V = \frac{\pi}{8}$ can be realized, e.g. by $V \in \Gr(2,4)$ spanned by the vectors \[ u = \left(
    \frac{1}{\sqrt{2}},  0,  \frac{1}{2},  \frac{1}{2} \right), \quad  v = \left( 
    0,  \frac{1}{\sqrt{2}},  -\frac{1}{2},  \frac{1}{2}
\right).\]
By the map described above, we have 
\[
V \mapsto \left(e_1,-\frac{1}{\sqrt{2}}e_2+\frac{1}{\sqrt{2}}e_3\right).
\]
Now we compute the angles between $e_i$ and each component of this point in $\mathbb{S}^2 \times \mathbb{S}^2$. For $e_1$, we have
\[ \lambda_1 = 0, \quad \lambda_2 = \lambda_3 = \frac{\pi}{2}, \]
and for $-\frac{1}{\sqrt{2}}e_2+\frac{1}{\sqrt{2}}e_3$, we have
\[ \rho_1 = \frac{\pi}{2}, \quad \rho_2 = \frac{3}{4} \pi, \quad \rho_3 = \frac{1}{4}\pi.\]
We obtain
$\min_{1 \leq i \leq 3}|\lambda_i-\rho_i|=\frac{\pi}{4}$
which shows that the upper bound is indeed tight.
\end{proof}

We now describe a problem originating from numerical linear algebra, closely related to Problem \ref{prob: best subspace}, and whose reformulations we attribute to Nesterenko \cite{Nesterenko}. The following conjecture was formulated in \cite{goreinov1997theory} and puts a bound on the \emph{last} principal angle:

\begin{conjecture}[\cite{Nesterenko}, Formulations 2, 3] \label{conj: nesterenko}
Let $1 \leq k < n$. If $A$ is an arbitrary $k \times n$ matrix with orthonormal rows, then there is a $k \times k$ submatrix of $A$ whose $k$-th singular value is at least $\frac1{\sqrt{n}}$. Equivalently, if $U$ is a $k$-dimensional subspace of $\RR^n$, then there is a $k$-dimensional coordinate plane $E$ such that the largest principal angle between $U$ and $E$ is at most $\arccos(\frac1{\sqrt{n}})$.
\end{conjecture}
For $k \in \{1,n-1\}$, a straightforward averaging argument shows that this conjecture is true. 
For $k=2$ and $n \geq 4$, this was recently proved in \cite{sengupta2026submatrices} and a criterion characterizing all tight solutions was given in \cite{nesterenko2026submatrices}. 
Previously, the only known case 
was $(n, k) = (4, 2)$ \cite{Nesterenko}. 

\begin{remark} \label{rem: alternative proof 4,2,2}
    An alternative proof of Conjecture \ref{conj: nesterenko} for $(n,k)=(4,2)$ can be formulated analogously to the proof of Proposition \ref{prop: first principal angle for n=4} using the identification of $\Gr(2,4)$ with $\left(\mathbb{S}^2 \times \mathbb{S}^2 \right)   / \{\pm 1\}$. 
\end{remark}

In Section \ref{subsection: nesterenko}, we prove Conjecture \ref{conj: nesterenko} for $(n, k) \in \{(6, 3), (7, 3)\}$, the smallest two open cases of the problem. Before proceeding to that discussion, we conclude this subsection by presenting several more equivalent optimization problems relating Problem \ref{prob: minimal t}, Conjecture \ref{conj: nesterenko}, and those described in \cite{acevedo2026nonconvexity}.

To begin, Nesterenko shows in \cite{nesterenko2024submatrices} that the $k=2$ case of  Conjecture \ref{conj: nesterenko} is equivalent to the value of
\[ \min \left\{ \max_{1 \leq i < j \leq n}  |z_i|+|z_j|-|z_i+z_j| \,\suchthat\, z_1,\ldots,z_n \in \CC, \, \sum_{j=1}^n |z_j|=1, \, \sum_{j=1}^n z_j=0\right\}\]
being $\frac{1}{n}$.
This formulation closely resembles the planar point configuration problems explored in \cite{acevedo2026nonconvexity}, recalling that we were interested in the following pairs of optimization problems:

\begin{problem}\label{problem: min s+t, t} \cite[Problem~4.1]{acevedo2026nonconvexity} Find
    \begin{align*}
        \mu_{n,d}^{\operatorname{tr}}  :=  & \min\left\{s+t\,\suchthat\, (1,\dots,1,s,t)\in\lambda(\mathcal{S}^{n,d})\right\}
    \end{align*}
and
     \begin{align*}
     \pi_{n,d}^{\operatorname{tr}}  :=  & \min\left\{t\,\suchthat\, (1,\dots,1,t,t)\in\lambda(\mathcal{S}^{n,d})\right\}.        
     \end{align*}
\end{problem}
Note that $\pi^{\operatorname{tr}}_{n,d} = t_{n,d,2}$.
\begin{problem}\label{problem: complex st, t} \cite[Proposition~4.3]{acevedo2026nonconvexity} Find
    \begin{align*}
    \mu_{n,d}^{\max}  :=  & \min\left\{\max_{S\in\binom{[n]}d}\sum_{s\in S}|z_s|+\left|\sum_{s\in S} z_s\right|\,\suchthat\,z_1,\dots,z_n\in\CC,\, \sum_{j=1}^n|z_j|=1\right\}
    \end{align*}
    and
    \begin{align*}
    \pi_{n,d}^{\max} :=  &
    \min\left\{\max_{S\in\binom{[n]}d}\sum_{s\in S}|z_s|+\left|\sum_{s\in S} z_s\right|\,\suchthat\,z_1,\dots,z_n\in\CC,\, \sum_{j=1}^n|z_j|=1,\, \sum_{j=1}^n z_j=0\right\}.
    \end{align*}
\end{problem}

We showed in \cite{acevedo2026nonconvexity} that these problems are related in the following manner:
\[
 \mu_{n,d}^{\tr} = 2 \left( 1- \frac{1}{\mu_{n,d}^{\max}}\right), \quad \pi_{n,d}^{\tr} = 1- \frac{1}{\pi_{n,d}^{\max}}.
\]

By the discussion above, we have several more equivalent optimization problems as below.

\begin{problem}\label{problem: spec radius st, t}
Find
    \begin{align*}
     \mu_{n,d}^{\rho}  :=  & \min\left\{\max_{S\in\binom{[n]}d}\lambda_{\max}(A_S A_S^\top)\,\suchthat\, A\in\RR^{2\times n},\, \tr(AA^\top)=2\right\}
    \end{align*}
and
   \begin{align*}
    \pi_{n,d}^{\rho}  :=  &
    \min\left\{\max_{S\in\binom{[n]}d}\lambda_{\max}(A_S A_S^\top)\,\suchthat\, A\in\RR^{2\times n},\, AA^\top=I_2\right\}.
    \end{align*}
\end{problem}

The following relations hold:
\[
\mu_{n,d}^{\operatorname{tr}} = 2\left( 1- \frac{1}{\mu_{n,d}^\rho}\right), \quad \mu_{n,d}^\rho = \mu_{n,d}^{\max}, \quad \pi_{n,d}^{\tr} = 1 - \frac{1}{\pi_{n,d}^{\rho}}, \quad \pi_{n,d}^{\rho} = \pi_{n,d}^{\max}~.
\]

\begin{problem}\label{problem: principal angle} Find
\begin{align*}
 \pi_{n,d}^\theta :=  & \max_{U \in \Gr(2,n)} \min_{J \in \binom{[n]}{d}} \theta_{J}^U,
\end{align*} 
where $\theta_J^U$ denotes the first principal angle between $U$ and $E_J$.
\end{problem}
We have the relations
\[ \pi^{\theta}_{n,d} = \theta_{n,d,2}, \qquad \pi_{n,d}^{\rho} = \cos^2 \left( \pi_{n,d}^{\theta}\right) = \alpha_{n,d,2}. \]

\subsection{A solution to the GTZ conjecture for \texorpdfstring{$(n, k) \in  \{(6, 3), (7, 3)\}$}{(n, k) E {(6, 3), (7, 3)}}} \label{subsection: nesterenko} For ease of discussion, we set $d = k$ in this subsection. Recall from Problem \ref{prob: min alpha u} and its discussion that we were interested in the maximal singular value among all $k \times k$ submatrices of a $k \times n$ matrix $A$ with orthonormal rows:
\[
\min_{\substack{A \in \RR^{k \times n} \\ AA^\top = I_k}} \max_{J \in \binom{[n]}{k}} \sigma_{\max}(A_J).
\]
Conjecture \ref{conj: nesterenko} suggests a similar formulation for Nesterenko's problem: indeed, it asks for the value of 
\[
\min_{\substack{A \in \RR^{k \times n} \\ AA^\top = I_k}}\max_{J \in \binom{[n]}{k}} \sigma_{\min}(A_J),
\]
and conjectures that this value is at least $\frac1{\sqrt{n}}$ for all $1 \leq k < n$. 

It is known that Conjecture \ref{conj: nesterenko} is true for $(n, k)$ if and only if it is true for $(n, n - k)$. It is also known to be true for $k = 1$, and recently it was proven for $k = 2$ \cite{sengupta2026submatrices}. The conjecture has been open for $3 \leq k \leq n - 3$, the smallest open case being $(n, k) = (6, 3)$. 

Using similar methods as in the proofs of Theorems \ref{thm: house optimality} through \ref{thm: icosahedral etf optimality}, we prove the conjecture for this case:

\begin{theorem} \label{thm: nesterenko 6,3} Conjecture \ref{conj: nesterenko} is true for $(n, k) = (6, 3)$; for every $A \in \RR^{3 \times 6}$ such that $AA^\top = I_3$, there is $J \in \binom{[6]}3$ such that $\sigma_{\min}(A_J) \geq \frac1{\sqrt6}$.
\end{theorem}

The proof also uses a Pl\"ucker coordinate formulation analogous to those given in Problems \ref{prob: real grassmannian} and \ref{prob:squared grassmannian}, together with analytic reductions and algebraic infeasibility certificates. We give a sketch of the proof below. The complete certificates and verification scripts in exact arithmetic are given in \cite{lee2026locally}.

\begin{proof}[Sketch of proof]
Suppose to the contrary that there exists $A \in \RR^{3 \times 6}$ such that $AA^\top = I_3$ and the inequality
\[
\sigma_{\min}(A_J) < \frac{1}{\sqrt{6}}
\]
holds for every $J \in \binom{[6]}3$. Put $P = A^\top A$ and let $x_J = \det A_J$ be its normalized Pl\"ucker coordinate. For each nonempty $L \subseteq [6]$ with $|L| \leq 3$, define
\[
g_L(x) = \det\left(P_L - \frac16I_{|L|}\right) = \sum_{J \in \binom{[6]}3} x_J^2 \left(-\frac16\right)^{|L| - |J \cap L|} \left(\frac56\right)^{|J \cap L|}.
\]
The assumption implies that for each $J \in \binom{[6]}3$ the matrix $P_J - \frac16I_3$ is not psd.  Hence this matrix has a negative principal minor, and so there exists $\emptyset \neq L \subseteq J$ such that $g_L(x) < 0$. In other words, we have
\[
\forall J \in \binom{[6]}3, \quad \exists \emptyset \neq L \subseteq J \quad \text{ such that } \quad g_L(x) < 0,
\]
where the Pl\"ucker coordinates $x_J$ also respect the Pl\"ucker relations and the normalization condition $\sum_{J \in \binom{[6]}3} x_J^2 =1$ as in Problem \ref{prob: real grassmannian}.

The new family of constraints gives several choices of $L$ for each $J$; therefore, we can rewrite the system of constraints as a disjunction of several systems each consisting of conjunctions of constraints. After symmetry reduction, there are $194$ orbits under $S_6$, so the whole system is feasible if and only if any one of $194$ systems is feasible. We rule out $192$ of these cases through rational linear certificates, and the other two cases are handled by non-linear polynomial certificates, completing the case-work and proving infeasibility.
\end{proof}

By an analogous approach, we prove Conjecture \ref{conj: nesterenko} for $(n, k) = (7, 3)$ (and hence also its dual case $(n, k) = (7, 4)$). 

\begin{theorem}\label{thm: nesterenko 7,3} Conjecture \ref{conj: nesterenko} is true for $(n, k) = (7, 3)$; for every $A \in \RR^{3 \times 7}$ such that $AA^\top = I_3$, there is $J \in \binom{[7]}3$ such that $\sigma_{\min}(A_J) \geq \frac1{\sqrt7}$.

\end{theorem}

The idea of the proof is similar to that of Theorem \ref{thm: nesterenko 6,3}, but with more computational case-work. This time, there are 604 symmetry classes under $S_7$, 602 of which are ruled out by linear and polynomial certificates. The other two families are excluded by parametrizing them on a bounded 12-dimensional domain, which is subdivided into 4,230,801 subdomains and exhaustively checked by interval bounds, local polynomial certificates, and signed Pl\"ucker certificates. We omit the full proof and leave the details to \cite{lee2026locally}.

Table  \ref{table: nesterenko} summarizes the solved cases of Conjecture \ref{conj: nesterenko}.

\begin{center}
\begin{table}[htbp] 
    \centering
    \caption{Current standings of known cases for the GTZ Conjecture (Conjecture \ref{conj: nesterenko}). Highlighted in green are our contributions to the problem.} 
    \begin{tabular}{|c|c|c|c|}
         \hline
         $(n, k)$ & Reference & Comments \\
         \hline
         $(n, 1), (n, n - 1)$ &  - & - \\
         \hline
         $(4, 2)$ &  \cite{Nesterenko} & \cellcolor{green!30} Also verified by Remark \ref{rem: alternative proof 4,2,2} \\
         \hline
         $(n, 2), (n, n - 2)$ & \cite{sengupta2026submatrices} & -\\
         \hline
         $(6, 3)$ & \cellcolor{green!30} Theorem \ref{thm: nesterenko 6,3} & - \\
         \hline
         $(7, 3), (7, 4)$ & \cellcolor{green!30} Theorem \ref{thm: nesterenko 7,3} & - \\
         \hline
    \end{tabular}
    \label{table: nesterenko}
\end{table}
\end{center}

\section{Symmetric spectra of invertible locally singular matrices} \label{Section: Spectra of locally singular matrices}

In this section we study which vectors are symmetric spectra of invertible locally singular matrices.
In \cite{blekherman2022hyperbolic} the authors initiated the first steps towards an understanding of which vectors lie in the intersection of $\bd \lambda(\S^{n,d})$ and $\bd H(e_d^n)$; pertinently, if $v \in \bd H(e_d^n)$, then $e_d^n(v)=0$. They focused on the case of vectors with precisely one negative entry. 

The authors of \cite{blekherman2022hyperbolic} also observed that vectors of eigenvalues of invertible locally singular matrices belong simultaneously to $\bd \lambda(\mathcal S^{n,d})$ and $\bd H(e_d^n)$. 
The matrix $G(n,d)$ can be seen as the prototype of an invertible $(n,d)$-locally singular matrix as the following classification demonstrates. 
\begin{theorem}[\cite{blekherman2022hyperbolic}, Theorem~2.8] \label{thm:diagonal congruence}
Let $2 < d < n-1$ or $(n,d)=(4,2)$. Then every invertible $(n,d)$-locally singular matrix $M$ is diagonally congruent to $G(n,d)$, i.e., there exists $D = \diag\{a_1,\ldots,a_n\} \in \operatorname{GL}_n(\RR)$ with $M=DG(n,d)D$.    
\end{theorem}

This result was then used to prove that $\lambda(\S^{n,d}) \subset H(e_d^n)$ is a strict inclusion for $d \not\in \{1,n-1,n\}$ \cite[Corollary~2.9]{blekherman2022hyperbolic}.
The eigenvalues of $G(n,d)$ are $\frac{d-n}{d-1}$ and $\frac{d}{d-1}$ with multiplicities 1 and $n-1$ respectively; and indeed, \[e_d^n\left(\frac{d-n}{d-1},\frac{d}{d-1},\ldots,\frac{d}{d-1}\right)=0.\] 
For $ 1 < d < n$, precisely one eigenvalue of a matrix diagonally congruent to $G(n,d)$ is negative and all others are positive by Sylvester's law of inertia. As will be shown in Proposition \ref{prop:gn2 inertia}, an analogous statement also extends to the previously unknown cases $(n,2)$ for all $n \geq 5$.

A characterization of the set of symmetric spectra attainable under diagonal congruences of $G(n,d)$ was asked for in \cite[Section~8]{blekherman2022hyperbolic}. A partial answer was given for the case $(n,d)=(4,2)$: every vector $v \in \bd H(e_2^4)$ with precisely one negative coordinate is contained in $ \lambda(\S^{4,2})$ \cite[Theorem~8.2]{blekherman2022hyperbolic}. The proof relied on real quantifier elimination in a computer algebra system, making the proof specific to the case $(n, d) = (4, 2)$. Nevertheless, an analogous statement for general $(n,d)$ was conjectured in \cite[Conjecture~8.1]{blekherman2022hyperbolic}.

We settle this conjecture by the following arguments. We characterize when a vector in $\RR^n$ is attainable as a symmetric spectrum under a diagonal congruence of $G(n, d)$ in Theorem \ref{thm: characterizing omega}. We prove that the set of all such vectors in $\lambda(\S^{n,d})$ is a full-dimensional subset of $\bd H(e_d^n)$ in Theorem \ref{thm: full-dimensional subset}. Our main result for this section, Theorem \ref{thm: horizontal line test}, provides a geometric explanation of when a vector is attainable in terms of curve analysis of a rational function, which admits a hand-checkable proof of the $(n, d) = (4,2)$ classification. Finally, our results allow us to disprove \cite[Conjecture~8.1]{blekherman2022hyperbolic} for all $(n, d)$ with $n \geq 5$ and $2 \leq d \leq n - 2$; we present an explicit family of points on $\bd H(e_d^n)$ with one negative coordinate that do not lie in $\lambda(\S^{n, d})$.

From now on, write $\mathrm{a} = (a_1,\ldots,a_n) \in \RR^n$ and $D=\diag\{\mathrm{a}\}$, so that
\begin{align}
    DG(n,d)D = \frac{d}{d-1}\diag\{a_1^2,\ldots,a_n^2\}-\frac{1}{d-1}\mathrm{a} \mathrm{a}^\top. \label{eq: DGD}
\end{align}

First, we establish that the diagonal matrices which fix the spectrum of $G(n,d)$ under diagonal congruence are the diagonal orthogonal matrices.
\begin{lemma}
Let $2 \leq d < n $ and $D = \diag\{a_1,\ldots,a_n\} \in \operatorname{GL}_n(\RR)$. Then $G(n,d)$ has the same spectrum as $DG(n,d)D$ if and only if $a_1,\ldots,a_n \in \{\pm 1\}$.
\end{lemma}
\begin{proof}
If $D = \diag\{\pm 1,\ldots, \pm 1\}$, then $D^{-1}=D$ and thus $G(n,d)$ and $DG(n,d)D$ are similar matrices. To prove the converse, assume that $G(n,d)$ and $DG(n,d)D$ have the same spectrum. By (\ref{eq: DGD}), we have \[ n=\frac{d-n}{d-1} + (n-1)\frac{d}{d-1}= \tr G(n,d) = \tr (DG(n,d)D) = \frac{d}{d-1}\sum_{i=1}^n a_i^2-\frac{1}{d-1}\sum_{i=1}^n a_i^2 = \sum_{i=1}^n a_i^2\]
and 
\[
\det(G(n,d))=\det(DG(n,d)D)=\det(D)^2 \det (G(n,d)) \quad \Longrightarrow \quad \det( D)^2 = \prod_{i=1}^n a_i^2 = 1. 
\]
Thus, the AM-GM inequality
\[ \frac{1}{n}\sum_{i=1}^n a_i^2 \geq \left(\prod_{i=1}^n a_i^2 \right)^\frac{1}{n}\]
holds with equality, which implies $a_1^2 = \ldots = a_n^2$. Thus, $a_1,\ldots,a_n \in \{\pm 1\}$ as desired.
\end{proof}
To determine the eigenvalues of $DG(n,d)D$ for a diagonal matrix $D$, we calculate its characteristic polynomial.

\begin{lemma}\label{lem: DGD characteristic polynomial}
Let $d \geq 2$ and $D = \diag\{a_1,\ldots,a_n\} \in \operatorname{GL}_n(\RR)$. The characteristic polynomial $p(t)=\det(DG(n,d)D-tI_n)$ of $DG(n,d)D$ equals 
 \[ p(t) =(-1)^n  \left( 1 + \sum_{i=1}^n \frac{a_i^2}{(d-1)}\frac{1}{t-\frac{d}{d-1}a_i^2}\right) \prod_{i=1}^n \left ( t- \frac{d}{d-1}a_i^2 \right).\]
 In particular, the eigenvalues of $DG(n,d)D$ do not depend on the signs of the diagonal entries of $D$.
\end{lemma}
\begin{proof}
   From the representation (\ref{eq: DGD}) of $DG(n,d)D$ we obtain 
   \[ (d-1)^np(t) = \det \left( \diag\{da_1^2-(d-1)t,\ldots,da_n^2-(d-1)t\} -  \mathrm{a} \mathrm{a}^\top\right).\]
   Observe that $(d-1)(DG(n,d)D - t I_n)$ is a rank-one update of the matrix 
   \[A =  \diag\{da_1^2-(d-1)t,\ldots,da_n^2-(d-1)t\} \in \RR[t]^{n \times n}\] by $(-\mathrm{a}) \mathrm{a}^\top$.
    By applying the matrix determinant lemma we obtain
    \begin{align*}
    (d-1)^np(t) &=  \prod_{i=1}^n \left( da_i^2-(d-1)t\right)- \sum_{i=1}^n a_i^2 \prod_{j=1, j \neq i}^n (da_j^2-(d-1)t)  \\
    & = (-1)^n(d-1)^n \left( \prod_{i=1}^n\left( t- \frac{d}{d-1}a_i^2 \right) + \sum_{i=1}^n\frac{a_i^2}{d-1} \prod_{j = 1, j\neq i}^n \left( t-\frac{d}{d-1}a_j^2\right)\right).
    \end{align*} 
    Dividing both sides by $(d - 1)^n$ and simplifying the right-hand side finishes the proof.
\end{proof}

From now on, fix an integer $d \geq 2$. For each $1 \leq i \leq n$, let 
\[
m_i = \frac{d}{d-1}a_i^2.
\]
Observe that any vector $(m_1,\ldots,m_n) \in \RR^n_{>0}$ can be realized for some choice of $\mathrm{a} \in (\RR\setminus\{0\})^n$. By Lemma \ref{lem: DGD characteristic polynomial}, the characteristic polynomial of $DG(n,d)D$ equals, up to sign, 

\begin{align} \label{eq: minimal polynomial in m_i}
 P(t)=  \left( 1 + \frac{1}{d} \sum_{i=1}^n \frac{m_i}{t-m_i}\right) \prod_{i=1}^n(t-m_i).  \end{align}

It turns out that $P(t)$ and its roots are deeply connected to a monic real-rooted polynomial with only positive roots.
Define the polynomial
\[
Q(t)= \prod_{i=1}^n(t-m_i),
\]
which has only positive roots, and observe that 
\[
P(t)=Q(t)+\sum_{i=1}^n \frac{m_i}{d} \prod_{\substack{1 \leq j \leq n \\ j \neq i}} (t-m_j)
\] by (\ref{eq: minimal polynomial in m_i}). 
Write
\[
P(t) = \sum_{i=0}^n P_it^{n-i} \quad \text{ and } \quad Q(t) = \sum_{i=0}^n Q_it^{n-i},
\] 
and let $\omega = (\omega_1, \ldots, \omega_n)$ denote the roots of $P(t)$. Equivalently, we may explicitly write
\[
P_i = (-1)^ie_i^n(\omega), \quad Q_i = (-1)^ie_i^n(m), \quad 0 \leq i \leq n.
\]

For $1 \leq i \leq n$ we have
\begin{align*}
  P_i &= Q_i + \sum_{j=1}^n \frac{m_j}{d} \cdot [t^{n-i}] \prod_{p =1, p \neq j}^n (t-m_p)  \\
  &  = Q_i + \sum_{j=1}^n \frac{m_j}{d} \cdot (-1)^{i-1} e_{i-1}^{n-1}(m_1,\ldots,\hat{m}_j,\ldots,m_n) \\
  & = Q_i + \frac{1}{d}(-1)^{i-1}ie_i^n(m) = \left( 1 - \frac{i}{d}\right)Q_i,
\end{align*} 
where we used the identity 
\[
\sum_{j=1}^n x_je_{i-1}^{n-1}(x_1,\ldots,\hat{x}_j,\ldots,x_n)=i \cdot e_i^n(x)
\]
for all $1 \leq i \leq n$. 
Note that the established relation between the coefficients of $P(t)$ and $Q(t)$ holds also for $i=0$. Thus
\begin{align} \label{eq: rel e_i(omega) and e_i(m)}
    (-1)^{i}e_i^n (\omega)= P_i = \left( 1-\frac{i}{d} \right) Q_i = (-1)^i \left( 1- \frac{i}{d} \right) e_i^n(m)
\end{align}
is valid for all $0 \leq i \leq n$. This shows that indeed $e_d^n(\omega)=0$ must hold (which we already know since $\omega \in \operatorname{bd}H(e_d^n)$). Moreover, all coefficients of $Q(t)$ except $Q_d$ are uniquely determined by $\omega$. Alternatively, equation (\ref{eq: minimal polynomial in m_i}) can be reformulated as
\[ dP(t) = (d-n)Q(t)+tQ'(t).\] This equation characterizes all attainable $\omega \in H(e_d^n)$ under diagonal congruences in terms of the existence of a monic polynomial $Q(t)$ whose roots lie on the positive axis and which satisfies the above differential equation. 
As a working condition we use the following equivalent one:

\begin{theorem}\label{thm: characterizing omega}
Let $2 \leq d < n$ and $\omega \in (\RR \setminus \{0\})^n$. Then $\omega$ consists of the eigenvalues of a matrix that is diagonally congruent to $G(n,d)$ if and only if there exists a vector $m \in \RR_{>0}^n$ satisfying 
\[
e_i^n(\omega) = \left(1- \frac{i}{d}\right)e_i^n(m)
\]
for all $1 \leq i \leq n$.
\end{theorem}
\begin{proof}
If $\omega$ are the eigenvalues of $DG(n,d)D$ for $D = \diag\{\mathrm{a}\}$, then we can choose $m_i = \frac{d}{d-1}a_i^2$ and obtain the claimed relation between $e_i^n(\omega)$ and $e_i^n(m)$ by (\ref{eq: rel e_i(omega) and e_i(m)}). Conversely, let $\omega \in (\RR\setminus\{0\})^n$ and suppose that $e_i^n(\omega)= \left(1- \frac{i}{d}\right)e_i^n(m)$ for all $1 \leq i \leq n$ for some $m \in \RR_{>0}^n$. 
By the discussion above, this implies
\[ P(t):=\prod_{i=1}^n (t-\omega_i) = \prod_{i=1}^n (t-m_i) + \sum_{i=1}^n \frac{m_i}{d} \prod_{\substack{1 \leq j \leq n \\ j \neq i}}(t-m_j).\]
Without loss of generality we can assume that $\omega_1 \leq \ldots \leq \omega_n$ and $m_1 \leq \ldots \leq m_n$. 
We first assume that all $m_i$ are distinct. Then the sign of 
\[
P(m_i)= \frac{m_i}{d}\prod_{\substack{1 \leq j \leq n \\ j \neq i}}(m_i-m_j)
\]
is $(-1)^{n-i}$. In particular, the signs of $P(m_i)$ alternate for all $1 \leq i \leq n$, which implies that $P(t)$ must have a root in each interval $(m_{i},m_{i+1})$ for all $1 \leq i \leq n-1$. So, $0 < \omega_2 < \ldots < \omega_n$ holds. 

Now if some of the $m_i$ are equal, then continuous dependence of the roots of $P(t)$ on its coefficients implies that $0 < \omega_2 \leq \ldots \leq \omega_n.$ 

Finally, we have \[0 = e_d^n(\omega) = \omega_1 e_{d-1}^{n-1}(\omega_2,\ldots,\omega_n)+e_d^{n-1}(\omega_2,\ldots,\omega_n)\]
which shows that $\omega_1 < 0$. We conclude that by taking
\[
a_i =\sqrt{\frac{(d-1)m_i}{d}},
\]
the matrix $DG(n,d)D$ has eigenvalues $\omega$. 
\end{proof}

Recall that $\bd H(e_d^n)$ is a subset of the hypersurface $\{e_d^n=0\}$. The following theorem shows that the set of vectors of eigenvalues attainable under diagonal congruences is a full-dimensional subset of the hypersurface $\{e_d^n=0\}$. 
For $(n,d)=(4,2)$ this was already known as a consequence of \cite[Theorem~8.2]{blekherman2022hyperbolic}.
\begin{theorem}\label{thm: full-dimensional subset}
    For all $2 \leq d \leq n-1$ the set of all vectors of eigenvalues of matrices diagonally congruent to $G(n,d)$ is a full-dimensional subset of the hypersurface $V_d:=\{ x \in \RR^n \mid e_d^n(x)=0\}$.
\end{theorem}

\begin{proof}
Consider the $n$-dimensional open set $U := \{m \in \RR^n \mid 0 < m_1 < \ldots < m_n\}$ and note that the map $E^n = (e_1^n,\ldots,e_n^n) : \RR^n \to \RR^n$ is a homeomorphism on the relative interior of any stratum of the Weyl chamber $\{x \in \RR^n \mid x_1 \leq x_2 \leq \ldots \leq x_n\}$; this follows from \cite[Corollary~1.2]{kostov1989geometric} and Newton's identities. Thus, $\mathcal{E}:=E^n(U)$ is a full-dimensional open set in $\RR^n$. Let $W:= \{ y \in \RR^n \mid y_d=0\}$ and consider the linear map 
\[T : \RR^n \to W, \quad T(x) = \left( \left( 1-\frac{i}{d}\right)x_i \right)_{1 \leq i \leq n},
\]
capturing the relation (\ref{eq: rel e_i(omega) and e_i(m)}). The map $T$ is a linear surjective map onto $W$. Then $T$ maps open sets onto open sets. So, $T(\mathcal{E})$ is a full-dimensional open subset of $W$. We also established in the proof of Theorem \ref{thm: characterizing omega} that the real roots $\omega$ corresponding to $T(E^n(m))$ for $m \in U$ are pairwise distinct. Applying again the fact that the map $E^n$ is a homeomorphism on the relative interior $C=\{x \in \RR^n \mid x_1 < x_2< \ldots < x_n\}$ of the Weyl chamber, we obtain that $({E^{n}}|_{C})^{-1}(T(\mathcal{E}))$ is an open subset of $V_d$. So, the set of realizable vectors of eigenvalues of matrices diagonally congruent to $G(n,d)$ contains an $(n-1)$-dimensional subset which proves that the set is a full-dimensional subset of $V_d$.   
\end{proof}

From now on, assume that $\omega \in \RR^n$ satisfies $\omega_1 < 0 < \omega_2 \leq \dots \leq \omega_n$ and $e_d^n(\omega)=0$ which is no restriction for symmetric spectra attainable under diagonal congruences of $G(n,d)$.
Then by Theorem \ref{thm: characterizing omega} the vector $\omega$ is attainable under diagonal congruences if and only if there exists a real-rooted monic polynomial $Q(t)$ having only positive roots and coefficients satisfying 
\[P_i = \left( 1-\frac{i}{d}\right) Q_i\]
for all $1 \leq i \leq n$. Note that $\omega$ determines all coefficients of $Q(t)$ uniquely except $Q_d$; in fact, we have 
\[
Q_i = \frac{d}{d-i}P_i
\]
for all $i \neq d$. So, $\omega$ is realizable if and only if for some $\Tilde{Q}_d \in \RR$ the polynomial 
\[
\Tilde{P}(t)=\sum_{\substack{0 \leq i \leq n \\ i \neq d}}\frac{d}{d-i}P_it^{n-i} + \Tilde{Q}_d t^{n-d}
\]
has only positive roots. Solving $\Tilde{P}(t)=0$ for $\Tilde{Q}_d$, we obtain that $\omega$ is attainable if and only if the rational function
\begin{align} \label{eq: F(t)}
 F(t) = t^{d-n}\sum_{\substack{0 \leq i \leq n \\ i \neq d}}\frac{d}{d-i}P_it^{n-i}     = t^{d-n}\sum_{\substack{0 \leq i \leq n \\ i \neq d}} Q_it^{n-i}
\end{align}
intersects a horizontal line in the interval $(0,\infty)$ in $n$ points counting multiplicity. Note that (\ref{eq: F(t)}) corresponds to finding $n$ positive points which satisfy $-\Tilde{Q}_d=F(t)$.
To determine if such a horizontal line exists we study the number of critical points of $F(t)$ in $(0,\infty)$. We find
\begin{align*}
    F'(t)= t^{d-n-1}\sum_{\substack{0 \leq i \leq n \\ i \neq d}}  \frac{d}{d-i} (d-n+n-i)P_it^{n-i} = dt^{d-n-1}\sum_{\substack{0 \leq i \leq n \\ i \neq d}} P_it^{n-i}=dt^{d-n-1}P(t),
\end{align*}
where we could include $P_dt^{n-d}$ in the sum as $P_d=0$. In particular, the critical points of $F(t)$ in $(0,\infty)$ are precisely the $n-1$ positive roots of $P(t)$ which we assume to be $\omega_2 \leq \ldots \leq \omega_n$ without loss of generality. 
We summarize this discussion in the main result of this section.

\begin{theorem}\label{thm: horizontal line test}
Let $2 \leq d <n$ and $\omega \in (\RR \setminus \{0\})^n$ satisfy $e_d^n(\omega) = 0$. Let
\[
P_i = (-1)^{i}e_i^n (\omega), \quad i \in \{0, \ldots, n\}.
\]
The following are equivalent:
\begin{enumerate}
    \item[(i)] There is an invertible diagonal matrix $D$ such that the symmetric spectrum of $DG(n, d)D$ is $\omega$;
    \item[(ii)] There is a horizontal line intersecting the rational function
    \[
    F(t) = t^{d - n}\sum_{\substack{0 \leq i \leq n \\ i \neq d}} \frac{d}{d - i}P_it^{n-i}
    \]
    $n$ times on the interval $(0, \infty)$, counting multiplicity.
\end{enumerate}
    
\end{theorem}

The statement concerning $(n,d)=(4,2)$ in the following proposition can already be found in \cite[Theorem~8.2]{blekherman2022hyperbolic}. In the cited work, the authors use real quantifier elimination to solve this question and state that they are not aware of an alternative proof which does not rely on computational methods. 
We present a simpler argument using curve analysis of rational functions. 

Moreover, we use this methodology to exhibit an explicit family of points that serves as a counterexample to \cite[Conjecture~8.1]{blekherman2022hyperbolic} in all cases where $n \geq 5$ and $2 \leq d \leq n - 2$. This demonstrates that the case $(n, d) = (4, 2)$ is very special due to the following curve analysis of $F(t)$.

\begin{proposition}
Every $\omega \in \bd H(e_2^4)$ with precisely one negative entry is a vector of eigenvalues of $DG(4,2)D$ for some diagonal matrix $D$ which is invertible if $\omega$ has no zero entry. Moreover, every point in $H(e_2^4)$ with one negative entry is contained in $\lambda(\S^{4,2})$, i.e., $H(e_2^4) \cap \{ x_1 < 0 \leq x_2 \leq x_3 \leq x_4 \} \subset \lambda(\S^{4,2})$.
\end{proposition}
\begin{proof}
Recall that the set $H(e_d^n)$ is convex and the set $\lambda(\S^{n,d})$ is star-shaped with respect to the nonnegative orthant \cite[Proposition~1.4]{kozhasov2023eigenvalues}. We can thus restrict our analysis to points in $\bd H(e_d^n)$ with one negative coordinate.

We first suppose that no coordinate is zero. Observe that for all $\omega \in \{e_2^4 = 0\} \cap \{ x_1 < 0 < x_2 \leq x_3 \leq x_4 \}$, the critical points of $F(t)$ are $\omega_2 \leq \omega_3 \leq \omega_4$. Each critical point is either a saddle point of $F(t)$ or a local extremum. If $\omega_2 < \omega_3 < \omega_4$, then there must exist a horizontal line passing through $F(t)$ in the interval $(0,\infty)$ at four distinct points. If exactly two $\omega_i$ are equal, say $\omega_2 = \omega_3$, then $F(t)$ intersects the horizontal line through $F(\omega_2)$ four times counting multiplicity. Namely, the intersection at $\omega_2$ has multiplicity three and $F(t)$ intersects again for some $t > \omega_4$. If $\omega_2 = \omega_3 = \omega_4$, then the intersection of $F(t)$ with the horizontal line $F(\omega_2)$ has multiplicity $4$ at $\omega_2$. \\
Now, suppose that $\omega \in \bd H(e_2^4)$ has one negative coordinate and one zero coordinate. We observe that exactly one coordinate of $\omega$ is zero: assume that $\omega_1 < 0 = \omega_2 \leq \omega_3 \leq \omega_4$, where 
\[0 =e_2^4(\omega)= \omega_1 (\omega_3+\omega_4)+\omega_3\omega_4, \quad 0 \leq e_1^4(\omega)= \omega_1+\omega_3+\omega_4.\]
If $\omega_3 = 0$, then $0 = \omega_1\omega_4$ implies $\omega_4 = 0$, but then $e_1^4(\omega)<0$ which cannot be true. So we must have $\omega_3 > 0$. Since $H(e_2^4)$ is a cone, we may let $\omega_1 = -1$ and the conditions $-(\omega_3+\omega_4)+\omega_3\omega_4 = 0$ and $-1+\omega_3+\omega_4 \geq 0$ together with the ordering of the coordinates imply that
\[
1 < \omega_3 \leq 2, \quad \omega_4 = \frac{\omega_3}{-1+\omega_3}.
\] For 
\[
M= \begin{bmatrix}
0 & 0 & 0 & 0 \\
0 & 1 & 1 & 1 \\ 
0 & 1 & 1 & -1 \\ 
0 & 1 & -1 & 1 
\end{bmatrix} 
\in \S^{4,2}
\]
and $D=\diag\{0,d_1,d_2,d_3\}$, we obtain
\[
DMD= \begin{bmatrix} 0 & 0 & 0 & 0 \\ 0 & d_1^2 & d_1d_2 & d_1d_3 \\ 0 & d_1d_2 & d_2^2 & -d_2d_3 \\ 0 & d_1d_3 & -d_2d_3 & d_3^2 \end{bmatrix}.
\] 
The characteristic polynomial $p(t)$ of $DMD$ is 
\[
p(t)= t^4-(d_1^2+d_2^2+d_3^2)t^3+4d_1^2d_2^2d_3^2t.
\]
Furthermore, observe that $M = \diag\{0,-1,1,1\} G(4,2)\diag\{0,-1,1,1\}$. 
By choosing 
\[
d_1^2=d_2^2 = \frac{\omega_3}{2\omega_3-2}, \quad d_3^2 = \omega_3-1 > 0,
\]
the scalars $d_1,d_2,d_3$ satisfy the two equations 
\begin{align*}
 d_1^2+d_2^2+d_3^2= \omega_3+\omega_4-1, \quad 4d_1^2d_2^2d_3^2=\omega_3\omega_4  
\end{align*} 
and \[
p(t)=t^4-(\omega_3+\omega_4-1)t^3+\omega_3\omega_4t=t(t+1)(t-\omega_3)(t-\omega_4).
\]
This proves that indeed $(-1,0,\omega_3,\omega_4) \in \lambda(\S^{4,2})$.
\end{proof}

\begin{figure}
   \centering
  \begin{subfigure}[t]{0.46\textwidth}
      \centering
      \includegraphics[height=40mm]{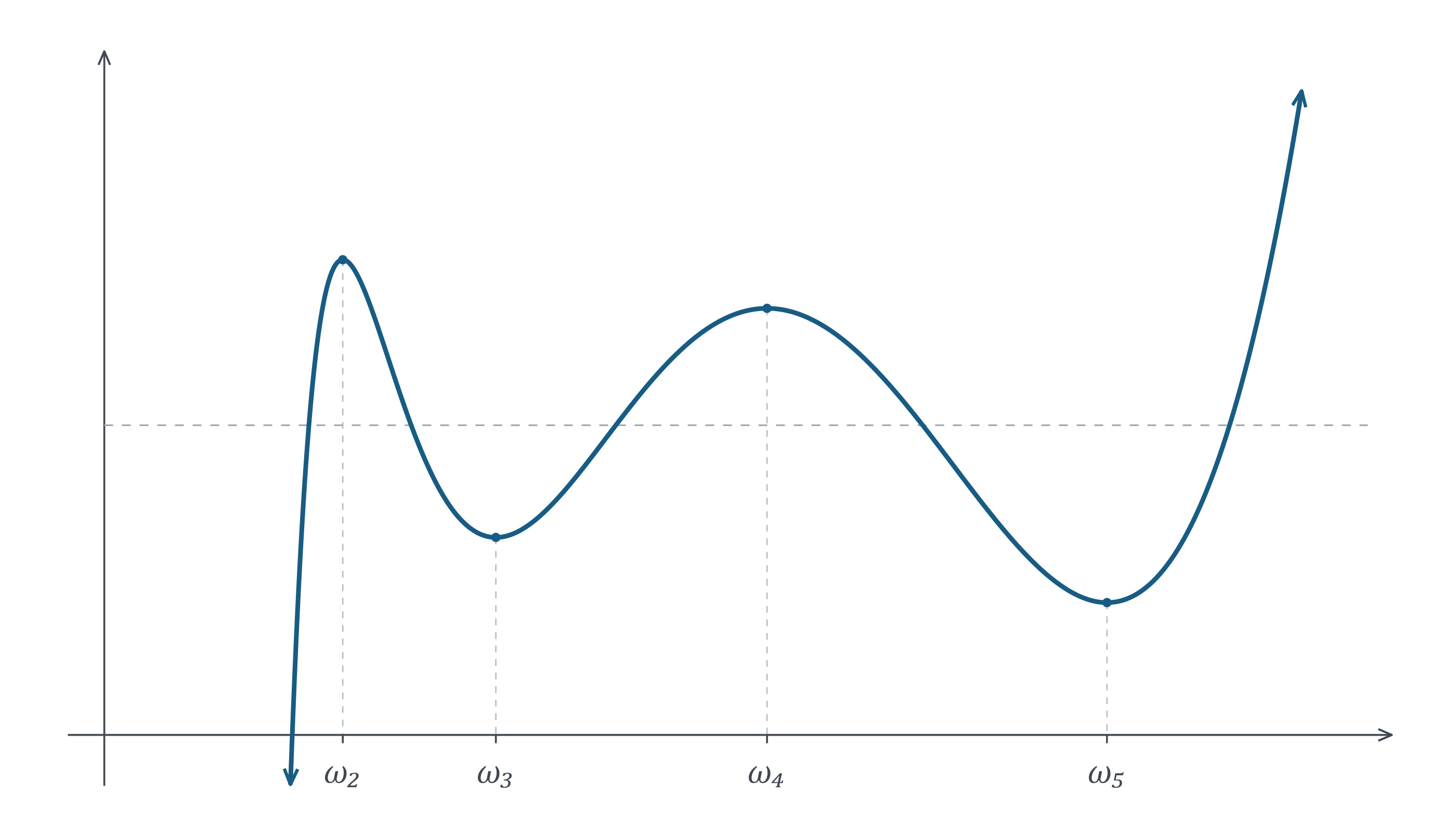}
  \end{subfigure}
  \begin{subfigure}[t]{0.46\textwidth}
      \centering
      \includegraphics[height=40mm]{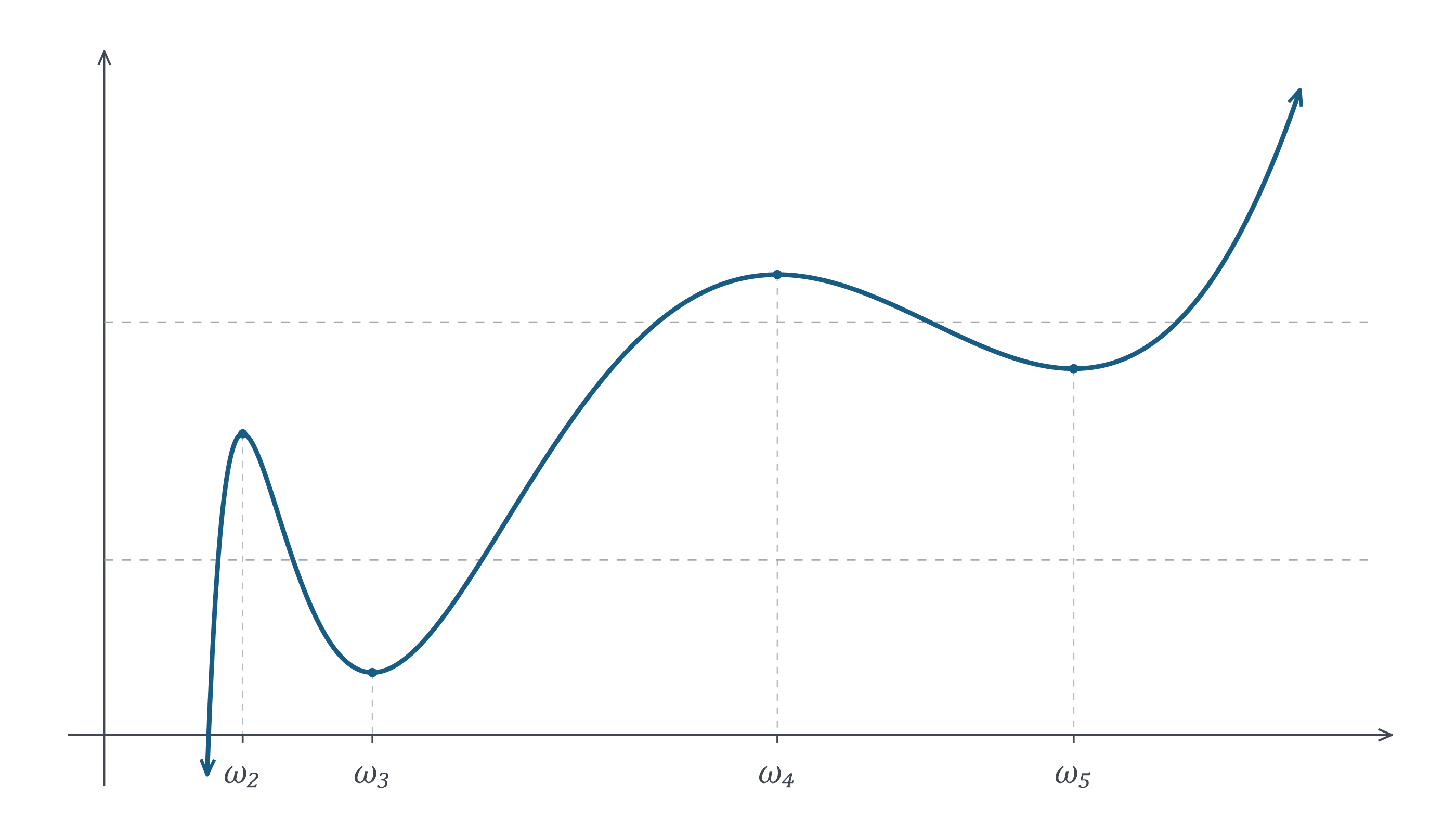}
  \end{subfigure}
    \caption{Graphs of two rational functions for the case $(n, d) = (5, 2)$. The labels $\omega_2$ and $\omega_4$ indicate the local maxima of each rational function, and the labels $\omega_3$ and $\omega_5$ denote the local minima. The graph on the left meets a horizontal line at 5 points, so the function satisfies (ii) of Theorem \ref{thm: horizontal line test}. The graph on the right fails this condition.}\label{fig:rational functions}
\end{figure}

Now we assume $n \geq 5$, and we describe the construction of a specific point on $\bd H(e_d^n)$ with one negative coordinate and observe the behavior of its associated rational function $F(t)$. Let $0 < \omega_2 < \cdots < \omega_n$ and let
\[
\omega_1 = -\frac{e_d^{n-1}(\omega_2, \ldots, \omega_n)}{e_{d-1}^{n-1}(\omega_2, \ldots, \omega_n)}.
\]
We know that $P_d = e_d^n(\omega) = 0$, $F'(t) = dt^{d-n-1}P(t)$, and the local extrema of $F(t)$ within $(0, \infty)$ are at $\omega_2, \ldots,  \omega_n$. Moreover, $\omega_j$ is a local minimum precisely when $j \equiv n \mod 2$, and a local maximum otherwise; we see this by observing  that $F'(t) > 0$ when $t > \omega_n$, and as we decrease $t$, the sign of $F'(t)$ flips each time we pass a critical point $\omega_i$. This is illustrated in Figure \ref{fig:rational functions}.

Now define
\[
L = \max_{j \equiv n \mod 2} F(\omega_j), \quad U = \min_{j \not\equiv n \mod 2}F(\omega_j). 
\]
We observe that if $L > U$, then there is no horizontal line that meets all $n$ monotonic branches of $F(t)$ on $(0, \infty)$, so $F(t)$ fails (ii) of Theorem \ref{thm: horizontal line test} and hence $\omega$ is not the symmetric spectrum of $DG(n, d)D$.

We now claim that, 
for each $n \geq 5$ and $2 \leq d \leq n - 2$,
\begin{align}
\omega_R := (\omega_1, 1, 2, \ldots, n - 3, R, R + 1) \in \bd H(e_d^n) \cap \{x_1 < 0 < x_2 \leq \cdots \leq x_n\} \setminus \lambda(\S^{n, d}) \label{eq: omega R claim}
\end{align}
when $R$ is taken to be sufficiently large. The proof strategy involves asymptotic analysis of $L$ and $U$ in terms of $R$ as $R \to \infty$ and showing that $L \gg U$. As it turns out, the behavior of $L$ and $U$ is different between the cases $d \geq 3$ and $d = 2$, which necessitates a case distinction. Furthermore, for the $d = 2$ case, a strengthening of the hypothesis of Theorem \ref{thm:diagonal congruence} will be needed.

\begin{lemma} \label{lemma:newton}
We have $e_d^n(\omega_R) = 0$ and $e_i^n(\omega_R) \geq 0$ for all $1 \leq i < d$. In particular, $\omega_R \in \bd H(e_d^n)$.
\end{lemma}

\begin{proof} 
For each $1 \leq i \leq d$, let
\[
b_i = e_i^{n-1}(1, 2, \ldots, n - 3, R, R + 1).
\]
We have that $e_i^n(\omega_R) = b_i + \omega_1b_{i-1}$, where $b_0 = 1$. Hence, 
\[
e_i^n(\omega_R) = b_i - \frac{b_d}{b_{d-1}}b_{i-1}.
\]
For $i = d$, this equals zero. If $i \leq d$, then we have by Newton's inequalities that 
\[
\frac{b_i}{b_{i-1}} \geq \frac{b_{i+1}}{b_i} \geq \cdots \geq \frac{b_d}{b_{d-1}},
\]
so it follows that 
\[
e_i^n(\omega_R) = b_{i-1}\left(\frac{b_i}{b_{i-1}} - \frac{b_d}{b_{d-1}}\right) \geq 0.
\]
Since $H(e_d^n)=\{x \in \RR^n \mid e_1^n(x)\geq0, \ldots, e_d^n(x) \geq 0\}$ we find $\omega_R \in \bd H(e_d^n)$.
\end{proof}

The following theorem proves our claim \eqref{eq: omega R claim} for $d \geq 3$.

\begin{theorem} \label{thm:conjecture counterexample k>=3} Let $n \geq 5$ and $3 \leq d \leq n - 2$. If $R$ is sufficiently large, then \eqref{eq: omega R claim} holds.
\end{theorem}

\begin{proof}
By Lemma \ref{lemma:newton}, we have that $\omega_R \in \bd H(e_d^n) \cap \{x_1 < 0 < x_2 \leq \cdots \leq x_n\}$, so by the discussion above, it is enough to show that the associated rational function $F(t)$ satisfies $L > U$. We will argue by asymptotic analysis that $L \gg U$ as $R \to \infty$.

We see that each coefficient $P_i$ is a rational function in $R$ and we compute
\[
\omega_1 = \mathcal{O}(1), \; \; P_0 = 1, \; \; P_1 = -2R + \mathcal{O}(1), \; \; P_2 = R^2 + \mathcal{O}(R), \; \; P_i = \mathcal{O}(R^2) \; \; \forall i \geq 3.
\]

Therefore, by expanding out $F(R + 1)$ in terms of the coefficients $P_i$ and collecting the $R^d$ terms, we obtain
\begin{align*}
F(R + 1) &= \left(1 - 2\cdot \frac{d}{d-1} + \frac{d}{d - 2}\right)R^d + \mathcal{O}(R^{d-1}) \\
&= \frac{2}{(d-1)(d-2)}R^d+ \mathcal{O}(R^{d-1}),
\end{align*}
whereas for any fixed small positive critical point $t$ (say, at $n - 4$), we have the value $F(t)$ is $\mathcal{O}(R^2)$. Hence, the local minimum $F(R + 1)$ dominates at least one local maximum, and thus $L \gg U$.
\end{proof}

For $(n,d)=(5,3)$ we verify that taking $R = 100$ is sufficient in Theorem \ref{thm:conjecture counterexample k>=3}.
Consider 
\[
\omega = \omega_{100} = \left(- \frac{30702}{10705},1,2,100,101\right) \in \RR^5.
\]
Note that \[e_1^5(\omega)=\frac{2153118}{10705}, \;e_2^5(\omega)=\frac{108333817}{10705},\; e_3^5(\omega)=0, \;e_4^5(\omega)=-\frac{726371804}{10705}, \;e_5^5(\omega)=-\frac{124036080}{2141}.\]
The associated rational function $F(t)$ from (\ref{eq: F(t)}) equals
\[ F(t)= t^{-2} \left(  t^5 - \frac{3229677}{10705}t^4+\frac{325001451}{10705}t^3+\frac{2179115412}{10705}t-\frac{186054120}{2141} \right).\]
The points $\omega_2,\omega_4$ are local maxima of $F(t)$ and $\omega_3,\omega_5$ are local minima of $F(t)$. However, since $\max \{F(\omega_3),F(\omega_5)\} = F(\omega_5)$ is significantly larger than $\min \{F(\omega_2),F(\omega_4)\}=F(\omega_2)$ the function $F(t)$ does not intersect any horizontal line in $(0,\infty)$ in five points counting multiplicity.

Up to this point, we used the fact that if the symmetric spectrum of an invertible matrix in $\S^{n, d}$ is a boundary point of $H(e_d^n)$, then the matrix is diagonally congruent to $G(n, d)$. As stated in Theorem \ref{thm:diagonal congruence}, this is true for $(n, d) = (4, 2)$ and for $n \geq 5$ and $3 \leq d \leq n - 2$. In general, this is false for $d = 2$ and $n \geq 5$; however, if we impose the additional hypothesis that exactly one eigenvalue is negative, then this is again true, as addressed in the following proposition.

\begin{proposition} \label{prop:gn2 inertia}
Let $n \geq 3$. A matrix $A \in \S^{n, 2}$ is invertible, locally singular, and has exactly one negative eigenvalue if and only if $A$ is diagonally congruent to $G(n, 2)$.
\end{proposition}

\begin{proof}
First, we see that $G(n, 2)$ itself is invertible, 2-locally psd, locally singular, and has exactly one negative eigenvalue. Moreover, diagonal congruence preserves all four of these properties. Hence, if $A$ is diagonally congruent to $G(n, 2)$, then $A$ too is invertible, 2-locally psd, locally singular, and has exactly one negative eigenvalue.

To prove the converse implication, let $A = (a_{ij}) \in \S^{n, 2}$ be invertible, locally singular, and have eigenvalues $
\lambda_1 < \lambda_2 \leq \cdots \leq \lambda_n $, where $\lambda_1 < 0 < \lambda_2$. For all indices $i < j$, we have $
a_{ii}a_{jj} - a_{ij}^2 = 0$. If $a_{ii} = 0$, then this forces a row and column to be all zeroes, contradicting the assumption that $A$ is nonsingular. Hence, every diagonal entry is positive, and by taking the diagonally congruent matrix
\[
DAD, \; \; D = \text{diag}\left\{a_{11}^{-1/2}, \, \ldots, \, a_{nn}^{-1/2}\right\},
\]
we may assume without loss of generality that $a_{ii} = 1$ for every index \(i\). This also means $a_{ij} \in \{\pm 1\}$ for all $i < j$ and so $A$ is a symmetric sign matrix with $1$'s on the diagonal.

For each triplet of indices $(i, j, k)$ such that $1 \leq i < j < k \leq n$, define the \emph{triangle product}
\[
\Delta_{ijk} := a_{ij}a_{ik}a_{jk}.
\]
Since each $a_{ij}$ is \(1\) or \(-1\), so is $\Delta_{ijk}$.

We claim that $\Delta_{ijk} = -1$ for all triplets $(i, j, k)$. Suppose to the contrary that $a_{ij}a_{ik}a_{jk} = 1$. 
The $3 \times 3$ principal submatrix $A_{\{i, j, k\}}$ is diagonally congruent by signs to 
\[
\begin{bmatrix}
1 & 1 & 1 \\
1 & 1 & 1 \\
1 & 1 & 1
\end{bmatrix},
\]
so we may assume without loss of generality that $a_{ij} = a_{ik} = a_{jk} = 1$. This submatrix has eigenvalues $\mu_1 = 0, \,\mu_2  =0,\, \mu_3 = 3$. But by Cauchy's Interlacing Theorem we have $\lambda_2 \leq \mu_2 = 0$, contradicting the assumption that $\lambda_2 > 0$.

Hence, every triangle product is $-1$. Now by choosing
\[
D = \text{diag}\left\{1, \, -a_{12}, \, \ldots, \, -a_{1n}\right\},
\]
we compute that $(DAD)_{ii} = 1$, and for all $i > 1$,
\[
(DAD)_{1i} = d_{11}d_{ii}a_{1i} = 1 \cdot (-a_{1i}) \cdot a_{1i} = -1,
\]
and for all $1 < i < j$,
\[
(DAD)_{ij} =  d_{ii}d_{jj}a_{ij} = (-a_{1i})(-a_{1j})(a_{ij}) = \Delta_{1ij} = -1.
\]
Thus, $DAD = G(n, 2)$.
\end{proof}

\begin{remark} An alternative proof, using results from spectral graph theory, can be found in Proposition \ref{prop:gn2 inertia revisited}.
\end{remark}

Therefore, our previous analysis of checking whether the associated rational function $F(t)$ intersects a horizontal line $n$ times within $(0, \infty)$ is still valid in the $d = 2$ case, again under the additional hypothesis that there is exactly one negative coordinate of $\omega$.

We will now argue that the earlier construction of $\omega_R$ also satisfies \eqref{eq: omega R claim} when $n \geq 5$ and $d = 2$. Similarly to the proof of Theorem \ref{thm:conjecture counterexample k>=3}, we will investigate asymptotics of a specific local minimum and maximum of $F(t)$. We remark that the proof of Theorem \ref{thm:conjecture counterexample k>=3} does not immediately apply in this case because $\omega_1 = \mathcal{O}(R)$.

\begin{lemma} \label{lemma:weighted average} If $h:[0, 1] \to \RR_{\geq 0}$ is continuous and strictly decreasing, then its weighted average is less than $\frac12$, i.e.
\[
\mu := \frac{\int_0^1 xh(x)dx}{\int_0^1h(x)dx} < \frac12.
\]
\end{lemma}

\begin{proof}
It is enough to show that 
\[
\int_0^1 \left(x - \frac12\right)h(x)dx < 0.
\]
By a change of variables, we get
\begin{align*}
\int_0^1 \left(x - \frac12\right)h(x)dx  &= \int_0^{1/2} \left(x - \frac12\right)h(x)dx  + \int_{1/2}^1 \left(x - \frac12\right)h(x)dx  \\
&=  \int_0^{1/2} -uh\left(\frac12 - u\right) du  + \int_0^{1/2} uh\left(\frac12 + u\right) du \\
&= \int_0^{1/2} u\left[h\left(\frac12 + u\right) - h\left(\frac12 - u \right)\right]du 
\end{align*}
and the integrand on the right-hand side is nonpositive because we have $h(\frac12 + u) < h(\frac12 - u)$ for $u > 0$.
\end{proof}

\begin{theorem}  \label{thm:conjecture counterexample k=2}
Let $n \geq 5$ and $d = 2$. If $R$ is sufficiently large, then \eqref{eq: omega R claim} holds.
\end{theorem}

\begin{proof}
Again, Lemma \ref{lemma:newton} already establishes that $\omega_R \in \bd H(e_2^n) \cap \{x_1 < 0 < x_2 \leq \cdots \leq x_n\}$, so we need only prove that $\omega_R \notin \lambda(\S^{n, 2})$, and it is enough to show that the associated rational function $F(t)$ satisfies $L > U$. We proceed by asymptotic analysis as $R \to \infty$.

First, we expand out $F(t)$ as 
\[
F(t) = t^2 + 2P_1t + \sum_{i=3}^n \frac{2}{2 - i}P_i t^{2-i}.
\]
Now we investigate the orders of each $P_i$ in terms of $R$. Starting with
\[
\omega_1 = -\frac{e_2^{n-1}(1, \ldots, n - 3, R, R + 1)}{e_1^{n-1}(1, \ldots, n - 3, R, R+ 1)} = -\frac{R^2 + \mathcal{O}(R)}{2R  + \mathcal{O}(1)} = -\frac{R}2 + \mathcal{O}(1),
\]
we have
\[
P_1 = (-1)e_1^n(\omega_R) = (-1)\left(\omega_1 + 2R + \mathcal{O}(1)\right) = -\frac32R + \mathcal{O}(1).
\]
Let
\[
a_i = e_i^{n-1}(1, \ldots, n - 3, R, R + 1), \quad b_j = e_j^{n-3}(1, 2, \ldots, n - 3).
\]
We have that, for $i \geq 3$,
\[
a_{i-1} = e_{i-3}^{n-3}(1, 2, \ldots, n - 3)R(R + 1) + \mathcal{O}(R) = b_{i-3} R^2  + \mathcal{O}(R),
\]
so we compute that
\[
e_i^n(\omega_R) = a_i + \omega_1 a_{i-1} = -\frac{b_{i-3}}2R^3 + \mathcal{O}(R^2)
\]
and hence
\[
P_i =(-1)^ie_i^n(\omega_R) = \frac{(-1)^{i-3}b_{i-3}}2R^3 + \mathcal{O}(R^2).
\]
In particular, if $i = 3$, then 
\[P_i(R + 1)^{2-i} = \frac12 R^2 + \mathcal{O}(R),\]
and if $i \geq 4$, then $P_i(R + 1)^{2-i}$ is at most $\mathcal{O}(R)$.

Putting this together, we see that $F(R + 1)$ can be computed as 
\begin{align*}
F(R + 1) &= (R + 1)^2 + 2\left(-\frac32R + \mathcal{O}(1)\right)(R + 1) -2\left(\frac12 R^2 + \mathcal{O}(R)\right) + \mathcal{O}(R) \\
&= -3R^2 + \mathcal{O}(R).
\end{align*}
Next, we will investigate the local maximum of $F(t)$ at $t_0 := n - 4$. Since $P_1$ is only $\mathcal{O}(R)$, we have that
\begin{align*}
F(t_0) &= \sum_{i=3}^n \frac{2}{2 - i}P_it_0^{2-i} + \mathcal{O}(R^2) \\
&= \sum_{j=0}^{n-3} \frac{2}{-j -1}\left(\frac{(-1)^{j}b_j}{2}R^3\right) t_0^{-j-1} + \mathcal{O}(R^2) \\
&= -\frac{1}{n - 4} \left[\sum_{j=0}^{n-3}\frac{(-1)^jb_j}{j + 1}(n - 4)^{-j}\right]R^3 + \mathcal{O}(R^2).
\end{align*}
It is now enough to prove that the number
\[
J := \sum_{j=0}^{n-3}\frac{(-1)^jb_j}{j + 1}(n- 4)^{-j}
\]
is positive, as this will imply that 
\[
L - U \geq F(R + 1) - F(t_0) = \frac{J}{n - 4}R^3 + \mathcal{O}(R^2) > 0
\]
for sufficiently large $R$.

First, we will rewrite $J$ as an integral as follows. From the identity
\[
\prod_{r=1}^{n-3}\left(1 - \frac{r}{n-4}x\right) = \sum_{j=0}^{n-3}(-1)^je_j^{n-3}(1, \ldots, n-3)(n-4)^{-j}x^j,
\]
we integrate both sides from $x=0$ to $x=1$ to find that
\[
\int_0^1 \prod_{r=1}^{n-3}\left(1 - \frac{r}{n-4}x\right)dx = \sum_{j=0}^{n-3}\frac{(-1)^je_j^{n-3}(1, \ldots, n-3)}{j + 1}(n-4)^{-j} = J.
\]
Let 
\[
h(x) = \prod_{r=1}^{n-4}\left(1 - \frac{r}{n-4}x\right),
\]
so that
\[
J = \int_0^1 \left(1-\frac{n-3}{n-4}x\right)h(x)dx.
\]
We observe that $h(x)$ is nonnegative, continuous, and strictly decreasing on $[0, 1]$. By Lemma \ref{lemma:weighted average}, we have that its weighted average $\mu$ over $[0, 1]$ is less than $1/2$. Rewriting $J$ again as
\[
J = \left(\int_0^1 h(x) dx\right)\left(1 - \frac{n - 3}{n - 4}\mu\right),
\]
we have that
\[
\mu < \frac12 \leq \frac{n - 4}{n - 3},
\]
which shows that $J$ is a product of two positive numbers and therefore is positive.
\end{proof}

Putting Theorems \ref{thm:conjecture counterexample k>=3} and \ref{thm:conjecture counterexample k=2} together gives a complete picture of when \cite[Conjecture~8.1]{blekherman2022hyperbolic} holds where $2 \leq d \leq n - 2$; namely, it holds only for the very special case $(n, d) = (4, 2)$ and fails for all $n \geq 5$ and $2 \leq d \leq n - 2$.

\section{Spectral graph theory}\label{sec: spectral graph theory}
Motivated by Proposition \ref{prop:gn2 inertia}, we want to study possible inertia of points on the boundary of $H(e_2^n)$ that are feasible as symmetric spectra of 2-locally psd matrices. In the proof of Proposition  \ref{prop:gn2 inertia}, we see that invertible and locally singular matrices in $\S^{n, 2}$ have a discrete structure; every such matrix is diagonally congruent to a sign matrix with $1$'s on the diagonal. 

In Proposition \ref{prop:nonsingular graphs}, we describe a connection to diagonal congruence classes of invertible and locally singular matrices in $\S^{n, 2}$ by way of a bijection with nonsingular graphs on $n - 1$ vertices, such that information about inertia of the two objects is preserved. This allows us to translate known results from spectral graph theory to statements about inertia on $\bd H(e_2^n)$ that are achievable as symmetric spectra of matrices in $\S^{n, 2}$.

As is standard in spectral graph theory, we will extend notation and terminology reserved for matrices to graphs, in the sense that we identify a graph $G$ with its adjacency matrix $A_G$. For instance, the \emph{eigenvalues} of $G$ are the eigenvalues of $A_G$, and the \emph{inertia} of $G$ is the inertia of $A_G$. 

We note that for $3 \leq d \leq n - 2$, the complete classification of boundary points of $H(e_d^n)$ that are achievable as symmetric spectra of $(n, d)$-locally singular matrices that are invertible is already known due to Theorem \ref{thm:diagonal congruence}.

\begin{proposition}\label{prop:nonsingular graphs}
There is a bijection $\mathcal{F}$  between diagonal congruence classes of invertible, locally singular matrices in $\S^{n, 2}$ and nonsingular graphs on $n - 1$ vertices, such that $\mathcal{F}$ relates the inertias of the two objects in the following way: if $[B]$ is a diagonal congruence class corresponding to a graph $\mathcal{F}([B]) = G$, then
\begin{align} 
\#\lambda_{>0}(B) = 1 + \#\lambda_{<0}(G), \; \; \; \; \#\lambda_{<0}(B) = \#\lambda_{>0}(G).\label{eq:inertia}
\end{align}
\end{proposition}

The proof involves transforming a matrix by a diagonal congruence, similar to the process described in \cite{ghorbani2026rankordergraphsseidel}, though our following proof was discovered independently.

\begin{proof} Let $B \in \S^{n, 2}$ be invertible and locally singular, and let us consider its diagonal congruence class. As in the proof of Proposition \ref{prop:gn2 inertia}, we may assume without loss that $B$ is a symmetric sign matrix with $1$'s on the diagonal; moreover, there is a unique representative of the diagonal congruence class of the form
\begin{align}
B = \begin{bmatrix}
1 & -\mathbf{1}^\top \\
-\mathbf{1} & C
\end{bmatrix} \label{eq:normalized}
\end{align}
where $C = (c_{ij})$ is an $(n - 1) \times (n - 1)$ symmetric sign matrix with $1$'s on the diagonal.

Define a simple undirected graph $G$ on vertex set $[n - 1]$ by putting an edge $ij$ exactly when $c_{ij} = -1$, and we will set $\mathcal{F}([B]) = G$. We see that $\mathcal{F}$ is a well-defined function from the family of diagonal congruence classes of invertible, locally singular matrices in $\S^{n, 2}$. We also have
\begin{align}
C - \mathbf{1}\mathbf{1}^\top = -2A_G, \label{eq:schur complement}
\end{align}
but $C - \mathbf{1}\mathbf{1}^\top$ is also the Schur complement of \(B\) with respect to the top-left $1$, so by the Haynsworth Inertia Additivity Formula, the inertias of the matrices are related as
\[
\In(B) = \In([1]) + \In(C - \mathbf{1}\mathbf{1}^\top) = (1, 0, 0) + \text{In}(-2A_G).
\]
Since the positive and negative eigenvalues of $-2A_G$ correspond to the negative and positive eigenvalues of $G$ respectively, we recover the number of eigenvalues by sign as in \eqref{eq:inertia}.

We see that $G$ is nonsingular because $B$ is nonsingular. We also see that $G$ is determined uniquely by the diagonal congruence class of $B$, and conversely every nonsingular graph on $n - 1$ vertices admits a diagonal congruence class on invertible and locally singular matrices in $\S^{n, 2}$ by way of  \eqref{eq:normalized} and \eqref{eq:schur complement}. We conclude that $\mathcal{F}$ is a bijection with the claimed property.
\end{proof}

As an immediate application, we may revisit Proposition \ref{prop:gn2 inertia} and state an equivalent proposition in the language of spectral graph theory.

\begin{proposition} \label{prop:gn2 inertia revisited}
A nonsingular graph has exactly one positive eigenvalue if and only if it is the complete graph. This implies Proposition \ref{prop:gn2 inertia}.
\end{proposition}

\begin{proof}
The starting point for the first part of this proposition is in \cite[Theorem~1]{smith1970spectrum}, which states that a graph $G$ has one positive eigenvalue if and only if $G$ is a complete multipartite graph together with isolated vertices: 
\[
G =  K_{r_1, \cdots, r_k} \sqcup mK_1.
\]
By imposing the additional hypothesis that $G$ is nonsingular, we see that it must have no isolated vertices, because an isolated vertex contributes a row of zeroes to the adjacency matrix. Also, each part of $G$ must consist of one vertex, because two vertices with the same neighbor set contribute two identical rows to the adjacency matrix. So, $m = 0$ and $r_1 = \cdots = r_k = 1$; hence, $G = K_k$. Conversely, we see that $K_k$ is indeed nonsingular and has exactly one positive eigenvalue.

By Proposition \ref{prop:nonsingular graphs}, we see that the diagonal congruence class of $G(n, 2)$ corresponds to $K_{n-1}$. By the first part of Proposition \ref{prop:gn2 inertia revisited}, this is the only graph on $n - 1$ vertices that is nonsingular and has exactly one positive eigenvalue. Translating this back into the language of matrices, we see that the diagonal congruence class of $G(n, 2)$ is the only class with exactly one negative eigenvalue.
\end{proof}

We now state some more results in the literature relating to negative eigenvalues of graphs. In \cite[Theorem~12]{akbari2004signatures}, the authors prove that there is a well-defined function $f: \NN \to \NN$ where $f(t)$ is the largest rank of a graph with at most $t$ negative eigenvalues, and they list the first three values of $f(t)$ as $f(1) = 2$, $f(2) = 5$, and $f(3) = 9$. Separately, in \cite{charles2013npo}, the authors define the function $NPO(k)$ as the smallest order $n$ of a graph, such that any graph of order $n$ has at least $k$ nonpositive eigenvalues. The authors prove that this quantity is well-defined, and they derive the first five values as $NPO(1) = 1$, $NPO(2) = 3$, $NPO(3) = 6$, $NPO(4) = 10$, and $NPO(5) = 16$.

Our search through the literature yielded no explicit relationship between these two functions in the two cited works, despite their resemblance. We address such a relationship formally in the following proposition.

\begin{proposition} \label{prop:f and npo}
For each $t \in \NN$, we have $f(t) = NPO(t + 1) - 1$.
\end{proposition}

The above proposition is an immediate consequence of \cite[Lemma~2.3]{elphick2026resolutionproblemmoharnonpositive}, but we provide a self-contained proof of the fact, which we found independently but nevertheless follows a similar proof strategy to the cited work.

\begin{proof}
First, we argue that $f(t) \leq NPO(t + 1) - 1$. Let $G$ be a graph with at most $t$ negative eigenvalues and rank $r$. We can find an $r \times r$ invertible principal submatrix of $A_G$. Take $H$ to be the induced subgraph indexed by the rows and columns of this principal submatrix; by Cauchy Interlacing, $H$ has at most $t$ negative eigenvalues. Now if $H$ had at least $NPO(t + 1)$ vertices, then by definition, it would have at least $t + 1$ nonpositive eigenvalues which all are negative since $H$ is nonsingular. So we conclude that $H$ has at most $NPO(t + 1) - 1$ vertices, establishing that $r \leq NPO(t + 1) - 1$. Taking the maximum of $r$ over all graphs $G$ with at most $t$ negative eigenvalues, we conclude that
\[
f(t) \leq NPO(t+ 1) - 1.
\]

Next, we argue that $f(t) \geq NPO(t + 1) - 1$. By definition of $NPO(t + 1)$, there is a graph $G$ on $NPO(t + 1) - 1$ vertices with at most $t$ nonpositive eigenvalues. Let $q$ and $z$ denote the number of negative and zero eigenvalues of $G$ respectively; we have  $q + z \leq t$.

Consider the graph $G' := G \sqcup (t - q)K_2$. Each copy of $K_2$ contributes exactly one positive and one negative eigenvalue to $G'$. So, the number of negative eigenvalues of $G'$ is 
\[
q + (t - q) = t
\]
and hence $G'$ is an admissible graph for $f(t)$. We compute its rank as
\begin{align*}
\text{rank } G' &= \text{rank } G + 2(t - q) \\
&= NPO(t + 1) - 1 - z + 2(t - q) \\
&\geq NPO(t + 1) - 1 - (t - q) + 2(t - q) \\
&\geq NPO(t + 1) - 1.   
\end{align*}
Hence, we have that
\[
f(t) \geq NPO(t + 1) - 1.
\]
Combining our two inequalities yields the promised equation.
\end{proof}

\begin{remark}
As a consequence of \cite[Theorem~4.7]{charles2013npo} and Proposition \ref{prop:f and npo}, we obtain the fourth value of $f(t)$ as $f(4) = 15$. The construction of an explicit nonsingular graph on 15 vertices with 4 negative eigenvalues is exhibited by \cite[Lemma~4.6]{charles2013npo}  and independently by \cite{chen2026counterexamples}.
\end{remark}

We are now ready to state a result about feasible inertia of locally singular matrices on the boundary of the hyperbolicity cone.

\begin{theorem} \label{thm:nonsingular inertia bound} If $n \geq f(t) + 2$, then an invertible and locally singular matrix in $\S^{n, 2}$ has at least $t + 2$ positive eigenvalues.
\end{theorem}

\begin{proof}
Seeking to prove the contrapositive, let $A \in \S^{n, 2}$ be invertible and locally singular with at most $t + 1$ positive eigenvalues. By \eqref{eq:inertia}, the induced graph $G = \mathcal{F}([A])$ has at most $t$ negative eigenvalues. Since $G$ is nonsingular, it has full rank and hence its order is at most $f(t)$. Since $n$ is one more than the order of $G$, we conclude that $n \leq f(t) + 1$.
\end{proof}

\begin{example} Taking $t = 1$ in the above theorem, we see that if $n \geq 4$, then any point in $\bd H(e_2^n) \cap \lambda(S^{n, 2})$ without a zero coordinate has at least three positive coordinates. For $n = 4$, this is consistent with our characterization of $\lambda(\S^{4, 2})$ in \cite{acevedo2026nonconvexity}.
\end{example}

The following theorem is a slight generalization of Theorem \ref{thm:nonsingular inertia bound} in terms of the rank of a (possibly singular) matrix that is locally singular in $\S^{n, 2}$.

\begin{theorem}\label{thm:inertia bound}
 Let $B \in \S^{n, 2}$ be locally singular, and let $r$ be its rank.  If $r \geq f(t) + 2$, then $B$ has at least $t + 2$ positive eigenvalues.   
\end{theorem}

\begin{proof}[Proof of Theorem \ref{thm:inertia bound}]
Since $B$ is symmetric of rank $r$, it has a nonsingular principal submatrix $B_J$ of order $r$. The principal submatrix $B_J$ is itself 2-locally psd and locally singular. By Theorem 5.5, it has at least $t + 2$ positive eigenvalues. Now, Cauchy's Interlacing Theorem implies that $B$ also has at least  $t + 2$ positive eigenvalues.
\end{proof}

In fact, the proof Proposition \ref{prop:gn2 inertia revisited} gives a construction of a matrix from a graph attaining $f(t)$. Consequently, we obtain the following.

\begin{theorem} \label{thm:inertia rank equivalence} For $t \geq 1$, we have
\[
f(t) + 1 = \max\left\{\operatorname{rank} B : B \in \S^{n, 2} \text{ is locally singular for some } n, \quad  \#\lambda_{>0}(B) \leq t + 1\right\}.
\]
\end{theorem}

As a final remark, we mention that the exact values of $f(t)$ are unknown for $t \geq 5$. A natural question to ask is whether $f(t)$ has any known bounds. Indeed, \cite[Theorem~5.2]{charles2013npo} and \cite[Lemma~3.5]{charles2013npo} give us, for $t \geq 4$,
\[
\frac{(t + 1)(t + 2)}2 \leq f(t) \leq R(K_{t + 2} - e, K_{t + 1}) - 1.
\]
We comment that these bounds are loose; for $t = 5$, the currently best known upper bound for $R(K_{7} - e, K_6)$, due to \cite{radziszowski2026small}, is $R(K_{7} - e, K_6) \leq 202$, and this gives us $21 \leq f(5) \leq 201$.

\subsection*{Declaration of generative AI and AI-assisted technologies in the manuscript preparation process}

The computations in Section \ref{subsection: nesterenko} were assisted by ChatGPT and Claude, the former of which provided the infeasibility certificates referenced in \cite{lee2026locally}. One of the implications in Theorem \ref{thm: real etf and 2-locally psd} was found by Gemini. The rest of the proof and exposition is due to the authors. ChatGPT and Claude were also used in proofreading of the manuscript. The authors assume full responsibility for all content.

\printbibliography
\end{document}